\documentclass[11pt,a4paper]{article}
\usepackage[margin=2cm]{geometry}
\usepackage[T1]{fontenc}
\usepackage{lmodern}
\usepackage{upquote}
\usepackage{amsmath,amssymb,amsthm}
\usepackage{array,booktabs,longtable,tabularx}
\usepackage{float}
\usepackage{cubedraw}
\newcolumntype{L}[1]{>{\raggedright\arraybackslash}m{#1}}
\newcommand{\LTcap}{\addtocounter{table}{-1}}

\usepackage[hidelinks]{hyperref}

\newtheorem{theorem}{Theorem}

\theoremstyle{definition}
\newtheorem{definition}[theorem]{Definition}
\theoremstyle{remark}

\newcommand{\beginnerworst}{246}
\newcommand{\beginnermean}{150.52}
\newcommand{\cfopworst}{87}
\newcommand{\cfopmean}{61.03}
\newcommand{\petrusworst}{73}
\newcommand{\petrusmean}{50.80}
\newcommand{\rouxworst}{78}
\newcommand{\rouxmean}{51.22}
\newcommand{\rouxstmworst}{65}
\newcommand{\rouxstmmean}{42.67}
\newcommand{\neutralsamples}{10000}
\newcommand{\cfopbest}{54.4}
\newcommand{\cfopbound}{66}
\newcommand{\petrusbest}{44.7}
\newcommand{\petrusbound}{55}
\newcommand{\rouxbest}{44.5}
\newcommand{\rouxbound}{56}
\newcommand{\rouxstmbest}{37.6}
\newcommand{\rouxstmbound}{46}

\newcommand{\alg}[1]{\texttt{#1}}

\title{Human Methods for the Rubik's Cube:\\
  A Survey with Exact Move Counts}
\author{Lu\'{\i}s M. S. Russo\\
  \small INESC-ID and Instituto Superior T\'ecnico,
  Universidade de Lisboa, Portugal\\
  \small \texttt{luis.russo@tecnico.ulisboa.pt}}
\date{December 2026}

\begin{document}

\maketitle

\begin{abstract}
  Every position of the Rubik's Cube can be solved in 20 moves,
  but people solve it with methods: short sequences of steps that
  can be learnt, each with its own small set of algorithms.  We
  survey four of them, the beginner's method and the three most
  popular speedsolving methods, CFOP, Petrus and Roux.  We define
  each method precisely and give its complete algorithm tables,
  drawn with a new picture of the cube that shows all 54 stickers
  at once, keeps the stickers of every piece together and gives
  corners, edges and centres different shapes.  For each method
  we compute exactly, by exhaustive search, the worst case and the
  average number of moves in the half turn metric: the beginner's
  method needs at most \beginnerworst{} moves (\beginnermean{} on
  average), CFOP \cfopworst{} (\cfopmean), Petrus \petrusworst{}
  (\petrusmean) and Roux \rouxworst{} (\rouxmean), or
  \rouxstmworst{} (\rouxstmmean) when slice moves count as one.
  Each worst case is attained by an
  explicit scramble.
\end{abstract}

\section{Introduction}

The Rubik's Cube\footnote{Rubik's and Rubik's Cube are registered
  trademarks of Spin Master Ltd.  This paper is not affiliated
  with or endorsed by Spin Master.} was invented in the spring of
1974 by Ern\H{o}
Rubik, then a teacher of interior design at the Academy of Applied
Arts and Crafts in Budapest, who was looking for a way to show
three-dimensional movement to his
students~\cite{reese,lemelson}.  He applied for a Hungarian patent
for his ``Magic Cube'' in January 1975, and it reached Hungarian
toy shops in 1977~\cite{reese,wired,rubik-cubed}.  It is still the
best known mechanical puzzle.  Its 43 quintillion
positions can all be solved in 20 moves, its ``God's
number''~\cite{rokicki}, but nobody solves it like that: finding a
shortest solution takes a computer.  People use \emph{methods}.  A
method splits the solve into a few steps, each of which brings a
few more pieces home without breaking the ones already solved.
Some steps are \emph{intuitive}: the solver finds the moves by
reasoning about a handful of pieces.  The others are
\emph{algorithmic}: the solver recognises the case and applies a
memorised sequence of moves, an \emph{algorithm}.

This paper is a survey of the human methods.  We describe the
beginner's method, which most people learn first, and the three
methods that speedsolvers use most: CFOP, named after its steps
(Cross, F2L, OLL, PLL) and popularised by Jessica Fridrich, who
published it online in 1997~\cite{wiki-cfop}; the method of Lars
Petrus~\cite{petrus}; and the method of Gilles
Roux~\cite{wiki-roux}, proposed in 2003~\cite{history-roux}.
For each method we give its steps and its complete algorithm
tables: 41 F2L cases, 57 OLL
cases, 21 PLL cases and 42 CMLL cases, each with an algorithm that
our program checks, and for the intuitive steps the number of
cases of each length with an example of each.

All the tables are drawn with one picture of the cube
(Section~\ref{sec:picture}).  It shows all 54 stickers at once,
like the familiar net, but unlike the net it never splits a
piece: the stickers of every corner and of every edge touch.  It
also gives each type of piece its own shape, so the picture shows
at a glance which stickers belong together and what they are.

Methods are compared by the number of moves they need, and we compute
it exactly.  Merino and Subercaseaux~\cite{demigod} recently needed an
upper bound on the moves of some human method, a ``Human's number'',
for their ``Demigod's number'', and took a count of the beginner's
method that they call conservative: 205 moves.  We ask how many moves
the beginner's method and the speedsolving methods need.  An exact
count needs a precise method, so we fix every choice a real solver
improvises, and describe each step as either solved optimally with the
moves the method allows, or by a single algorithm from a fixed
table.  Table~\ref{tab:summary} has the results.

\begin{table}[ht]
  \centering
  \begin{tabular}{@{}lrrrr@{}}
    \toprule
    & \multicolumn{2}{c}{Fixed colour}
    & \multicolumn{2}{c}{Best colour} \\
    \cmidrule(lr){2-3}\cmidrule(l){4-5}
    Method & Worst & Mean & Worst & Mean \\
    \midrule
    Beginner's   & \beginnerworst & \beginnermean & & \\
    CFOP & \cfopworst & \cfopmean
           & ${\ge}\,$\cfopbound & \cfopbest \\
    Petrus & \petrusworst & \petrusmean
           & ${\ge}\,$\petrusbound & \petrusbest \\
    Roux (HTM) & \rouxworst & \rouxmean
           & ${\ge}\,$\rouxbound & \rouxbest \\
    Roux (STM) & \rouxstmworst & \rouxstmmean
           & ${\ge}\,$\rouxstmbound & \rouxstmbest \\
    \midrule
    Demigod's number~\cite{demigod} & ${\le}\,36$ & & & \\
    God's number~\cite{rokicki} & 20 & & & \\
    \bottomrule
  \end{tabular}
  \caption{Worst case and average number of moves of each
    method.  HTM counts every face turn as one move; STM also
    counts slice turns as one move, which matters for Roux.
    \emph{Fixed colour}: the first pieces are always yellow;
    exact values.  \emph{Best colour}: the solver picks, for each
    scramble, the bottom colour that gives the fewest moves in
    total (Section~\ref{sec:colour}); the mean is estimated on
    \neutralsamples{} random scrambles, and the worst case lies
    between the bound found by search and the fixed colour worst
    case.  \emph{Demigod's number}: an upper bound on the moves
    needed for any position, shown with high confidence by
    sampling~\cite{demigod}; \emph{God's number}: the exact
    maximum~\cite{rokicki}.}
  \label{tab:summary}
\end{table}

Two observations make the computation easy.  First, each step
only looks at a few pieces, so its worst case and its average can
be found by exhaustive search over a small space.  Second, under a
simple condition that all our steps satisfy, the worst case of a
method is the sum of the worst cases of its steps, and its
average is the sum of their averages (Section~\ref{sec:count}).
For the worst case we also build, for each method, a scramble on
which the method needs exactly that many moves
(Appendix~\ref{app:cert}).

Our count of the beginner's method, \beginnerworst{} moves, is larger
than the 205 of Merino and Subercaseaux.  Their versions of the steps
differ from ours, but more importantly the bounds they give for the
seven steps, 20, 60, 80, 18, 21, 24 and 42
moves~\cite[Appendix~A]{demigod}, add up to 265, not 205.  This does
not affect their method, which only needs some valid bound. Petrus
gives a Human's number of \petrusworst{}.  In the concentration bound
of Merino and Subercaseaux the constant $648\,534$ comes from
$205^2/(2\cdot 0.18^2)$; with \petrusworst{} it drops to
$73^2/(2\cdot0.18^2)\approx 82\,238$, so about eight times fewer
samples give the same confidence.

\section{The cube}

The cube is made of 26 visible pieces, or \emph{cubies}, held by
a core.  There are three types of pieces:
\begin{itemize}
  \item 6 \emph{centres}, in the middle of each face, with one
    sticker each;
  \item 12 \emph{edges}, between two faces, with two stickers;
  \item 8 \emph{corners}, between three faces, with three
    stickers.
\end{itemize}
A move turns one layer of nine pieces by a quarter or a half
turn.  The centres are fixed to the core, so turning a face only
spins its centre: the centres never move relative to each other,
and their colours say which colour each face must have when the
cube is solved.  The centres are therefore invariant in the
methods that only turn faces, such as the beginner's method, CFOP
and Petrus.  Roux also turns the middle layer between L and R,
which moves four centres, so it must solve them too.

A move takes corners to corners and edges to edges: a piece can
change its position and its orientation, but never its type.  An
edge in its position can be flipped, in two ways, and a corner can
be twisted, in three.  So a position of the cube is a permutation
of the 8 corners, a permutation of the 12 edges and their
orientations, subject to three constraints that every move keeps:
the twists of the corners add up to a multiple of three, the flips
of the edges are even, and the two permutations have the same
parity.  This gives
\[
  \frac{8!\cdot3^8\cdot12!\cdot2^{12}}{3\cdot2\cdot2}
  = 43\,252\,003\,274\,489\,856\,000
\]
positions.  Every method of this survey solves the pieces in
groups: it brings some pieces to their positions, with the right
orientation, while keeping the pieces it has solved before.

We use the colour scheme of Problem~B of the MIUP~2024
programming contest~\cite{miup}: white on top (U), green in front
(F), red on the right (R), and therefore orange on the left (L),
blue at the back (B) and yellow at the bottom (D).

\paragraph{Moves.}
We use Singmaster's notation~\cite{singmaster}.  The letters U, D,
L, R, F, B turn a face a quarter turn clockwise, as seen from
outside the cube; a prime turns it counterclockwise and a 2 turns
it half a turn.  The slice M is the layer between L and R, turned
like L; the lower case letters r, l, u, d, f, b turn a face
together with the adjacent middle layer; and x, y, z turn the
whole cube like R, U and F.  Rotations of the whole cube cost
nothing.

\paragraph{Metrics.}
In the half turn metric (HTM) every turn of a face, by any
amount, is one move.  A wide turn such as r is a face turn
followed by a rotation, so it is one move, while a slice turn
such as M is two face turns and a rotation, so it is two moves.
In the slice turn metric (STM) slice turns are also one move.
The metric of the Demigod paper and of God's number is HTM.

\paragraph{AUF.}
A turn of the U layer that adjusts the last layer before or
after an algorithm is called an AUF.  We count AUFs.

\section{Drawing the cube}
\label{sec:picture}

\begin{figure}[ht]
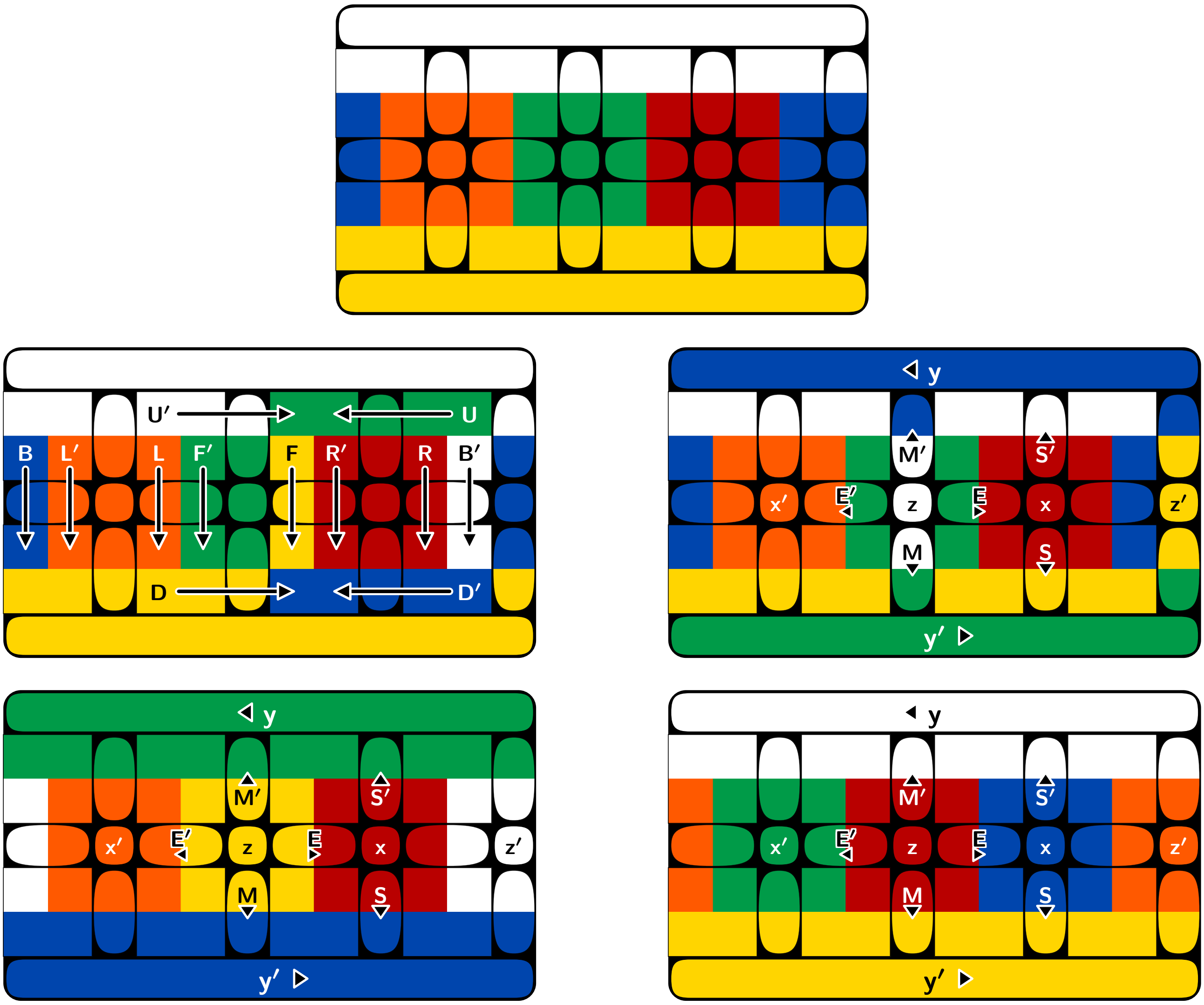

  \centering
  \cubeflat[scale=3.5]{%
    WWWWWWWWWOOOOOOOOOGGGGGGGGGRRRRRRRRRBBBBBBBBBYYYYYYYYY}

  \bigskip
  {\cubearrowstrue
  \cubeflat[scale=3.5]{%
    WWGWWGWWGOOOOOOOOOGGYGGYGGYRRRRRRRRRWBBWBBWBBYYBYYBYYB}}\hfill
  {\cuberouxtrue
  \cubeflat[scale=3.5]{%
    WBWWBWWBWOOOOOOOOOGWGGWGGWGRRRRRRRRRBYBBYBBYBYGYYGYYGY}}

  \bigskip
  {\cuberouxtrue
  \cubeflat[scale=3.5]{%
    GGGGGGGGGOOOOOOOOOYYYYYYYYYRRRRRRRRRWWWWWWWWWBBBBBBBBB}}\hfill
  {\cuberouxtrue
  \cubeflat[scale=3.5]{%
    WWWWWWWWWGGGGGGGGGRRRRRRRRRBBBBBBBBBOOOOOOOOOYYYYYYYYY}}
  \caption{Top, the solved cube.  Middle left, the cube after
    the move R, with the face turns.
    Each arrow starts on the sticker named after its move: the
    right column of a side face for the clockwise turn, the left
    column for the counterclockwise turn, and a corner of the U
    and D strips for the turns of U and D.  Middle right,
    the cube after the move M, with the moves that Roux adds: the
    slices M and S, on the middle edges of F and R, the slice E,
    beside the centre of F, and the rotations x, y and z, on the
    centres.  Bottom, the same marks after the rotations x
    (left) and y (right).}
  \label{fig:pictures}
\end{figure}

A picture of the cube in a table of algorithms must show the case
at a glance, and should be legible when it is small.
Figure~\ref{fig:pictures} shows our picture of the solved cube,
then after the move R,
with the face turns, and after the slice move M and the
rotations x and y, with the moves of Roux.

Our picture refines the text picture that the author designed
for Problem~B of MIUP~2024~\cite{miup}, which writes the stickers of
the four side faces as three rows of letters, and the eight outer
stickers of U and of D as a row of letters above and below them,
without their centres.  We add the centres of U and D, keep the
stickers of every piece together and give each type of piece its
own shape.

The four side faces L, F, R and B are drawn as in the usual net,
except that the last column of B is moved to the front, next to
L.  The U face is drawn as a strip above them: its centre is the
long sticker, and its other eight stickers lie in a row, each next
to the side face it touches.  An edge sticker sits above the
middle column of its side face, and a corner sticker spans the two
side faces it touches.  The D face is drawn the same way below.
A corner is a square, made of its three stickers; an edge is a
superellipse cut into two halves, one for each colour;
and a centre is a squircle, stretched for U and D.
Grey stickers are those that do not matter at that point.  The
picture is a macro of a small \LaTeX{} package,
\verb|cubedraw.sty|, that takes the 54 colours of a state; it is
generated by our programs, which also draw it on a web page where
the faces can be turned (see the Software paragraph of the
Discussion).

\begin{figure}[ht]
  \centering
  \begin{minipage}[b]{0.32\linewidth}\centering
\begin{tikzpicture}[scale=0.3,line width=.3pt]
\filldraw[fill=cubeW] (3,-1) rectangle +(1,1);
\filldraw[fill=cubeW] (4,-1) rectangle +(1,1);
\filldraw[fill=cubeG] (5,-1) rectangle +(1,1);
\filldraw[fill=cubeW] (3,-2) rectangle +(1,1);
\filldraw[fill=cubeW] (4,-2) rectangle +(1,1);
\filldraw[fill=cubeG] (5,-2) rectangle +(1,1);
\filldraw[fill=cubeW] (3,-3) rectangle +(1,1);
\filldraw[fill=cubeW] (4,-3) rectangle +(1,1);
\filldraw[fill=cubeG] (5,-3) rectangle +(1,1);
\filldraw[fill=cubeO] (0,-4) rectangle +(1,1);
\filldraw[fill=cubeO] (1,-4) rectangle +(1,1);
\filldraw[fill=cubeO] (2,-4) rectangle +(1,1);
\filldraw[fill=cubeO] (0,-5) rectangle +(1,1);
\filldraw[fill=cubeO] (1,-5) rectangle +(1,1);
\filldraw[fill=cubeO] (2,-5) rectangle +(1,1);
\filldraw[fill=cubeO] (0,-6) rectangle +(1,1);
\filldraw[fill=cubeO] (1,-6) rectangle +(1,1);
\filldraw[fill=cubeO] (2,-6) rectangle +(1,1);
\filldraw[fill=cubeG] (3,-4) rectangle +(1,1);
\filldraw[fill=cubeG] (4,-4) rectangle +(1,1);
\filldraw[fill=cubeY] (5,-4) rectangle +(1,1);
\filldraw[fill=cubeG] (3,-5) rectangle +(1,1);
\filldraw[fill=cubeG] (4,-5) rectangle +(1,1);
\filldraw[fill=cubeY] (5,-5) rectangle +(1,1);
\filldraw[fill=cubeG] (3,-6) rectangle +(1,1);
\filldraw[fill=cubeG] (4,-6) rectangle +(1,1);
\filldraw[fill=cubeY] (5,-6) rectangle +(1,1);
\filldraw[fill=cubeR] (6,-4) rectangle +(1,1);
\filldraw[fill=cubeR] (7,-4) rectangle +(1,1);
\filldraw[fill=cubeR] (8,-4) rectangle +(1,1);
\filldraw[fill=cubeR] (6,-5) rectangle +(1,1);
\filldraw[fill=cubeR] (7,-5) rectangle +(1,1);
\filldraw[fill=cubeR] (8,-5) rectangle +(1,1);
\filldraw[fill=cubeR] (6,-6) rectangle +(1,1);
\filldraw[fill=cubeR] (7,-6) rectangle +(1,1);
\filldraw[fill=cubeR] (8,-6) rectangle +(1,1);
\filldraw[fill=cubeW] (9,-4) rectangle +(1,1);
\filldraw[fill=cubeB] (10,-4) rectangle +(1,1);
\filldraw[fill=cubeB] (11,-4) rectangle +(1,1);
\filldraw[fill=cubeW] (9,-5) rectangle +(1,1);
\filldraw[fill=cubeB] (10,-5) rectangle +(1,1);
\filldraw[fill=cubeB] (11,-5) rectangle +(1,1);
\filldraw[fill=cubeW] (9,-6) rectangle +(1,1);
\filldraw[fill=cubeB] (10,-6) rectangle +(1,1);
\filldraw[fill=cubeB] (11,-6) rectangle +(1,1);
\filldraw[fill=cubeY] (3,-7) rectangle +(1,1);
\filldraw[fill=cubeY] (4,-7) rectangle +(1,1);
\filldraw[fill=cubeB] (5,-7) rectangle +(1,1);
\filldraw[fill=cubeY] (3,-8) rectangle +(1,1);
\filldraw[fill=cubeY] (4,-8) rectangle +(1,1);
\filldraw[fill=cubeB] (5,-8) rectangle +(1,1);
\filldraw[fill=cubeY] (3,-9) rectangle +(1,1);
\filldraw[fill=cubeY] (4,-9) rectangle +(1,1);
\filldraw[fill=cubeB] (5,-9) rectangle +(1,1);
\end{tikzpicture}\\[2pt]
\small net
\end{minipage}\hfill
\begin{minipage}[b]{0.32\linewidth}\centering
\begin{tikzpicture}[scale=0.55,line width=.3pt]
\filldraw[fill=cubeG] (0,2) -- (1,2) -- (1,3) -- (0,3) -- cycle;
\filldraw[fill=cubeR] (3,2) -- (3.5,2.4) -- (3.5,3.4) -- (3,3) --
  cycle;
\filldraw[fill=cubeW] (1.5,4.2) -- (2.5,4.2) -- (2,3.8) -- (1,3.8) --
  cycle;
\filldraw[fill=cubeG] (1,2) -- (2,2) -- (2,3) -- (1,3) -- cycle;
\filldraw[fill=cubeR] (3.5,2.4) -- (4,2.8) -- (4,3.8) -- (3.5,3.4) --
  cycle;
\filldraw[fill=cubeW] (2.5,4.2) -- (3.5,4.2) -- (3,3.8) -- (2,3.8) --
  cycle;
\filldraw[fill=cubeY] (2,2) -- (3,2) -- (3,3) -- (2,3) -- cycle;
\filldraw[fill=cubeR] (4,2.8) -- (4.5,3.2) -- (4.5,4.2) -- (4,3.8) --
  cycle;
\filldraw[fill=cubeG] (3.5,4.2) -- (4.5,4.2) -- (4,3.8) -- (3,3.8) --
  cycle;
\filldraw[fill=cubeG] (0,1) -- (1,1) -- (1,2) -- (0,2) -- cycle;
\filldraw[fill=cubeR] (3,1) -- (3.5,1.4) -- (3.5,2.4) -- (3,2) --
  cycle;
\filldraw[fill=cubeW] (1,3.8) -- (2,3.8) -- (1.5,3.4) -- (0.5,3.4) --
  cycle;
\filldraw[fill=cubeG] (1,1) -- (2,1) -- (2,2) -- (1,2) -- cycle;
\filldraw[fill=cubeR] (3.5,1.4) -- (4,1.8) -- (4,2.8) -- (3.5,2.4) --
  cycle;
\filldraw[fill=cubeW] (2,3.8) -- (3,3.8) -- (2.5,3.4) -- (1.5,3.4) --
  cycle;
\filldraw[fill=cubeY] (2,1) -- (3,1) -- (3,2) -- (2,2) -- cycle;
\filldraw[fill=cubeR] (4,1.8) -- (4.5,2.2) -- (4.5,3.2) -- (4,2.8) --
  cycle;
\filldraw[fill=cubeG] (3,3.8) -- (4,3.8) -- (3.5,3.4) -- (2.5,3.4) --
  cycle;
\filldraw[fill=cubeG] (0,0) -- (1,0) -- (1,1) -- (0,1) -- cycle;
\filldraw[fill=cubeR] (3,0) -- (3.5,0.4) -- (3.5,1.4) -- (3,1) --
  cycle;
\filldraw[fill=cubeW] (0.5,3.4) -- (1.5,3.4) -- (1,3) -- (0,3) --
  cycle;
\filldraw[fill=cubeG] (1,0) -- (2,0) -- (2,1) -- (1,1) -- cycle;
\filldraw[fill=cubeR] (3.5,0.4) -- (4,0.8) -- (4,1.8) -- (3.5,1.4) --
  cycle;
\filldraw[fill=cubeW] (1.5,3.4) -- (2.5,3.4) -- (2,3) -- (1,3) --
  cycle;
\filldraw[fill=cubeY] (2,0) -- (3,0) -- (3,1) -- (2,1) -- cycle;
\filldraw[fill=cubeR] (4,0.8) -- (4.5,1.2) -- (4.5,2.2) -- (4,1.8) --
  cycle;
\filldraw[fill=cubeG] (2.5,3.4) -- (3.5,3.4) -- (3,3) -- (2,3) --
  cycle;
\end{tikzpicture}\\[2pt]
\small perspective
\end{minipage}\hfill
\begin{minipage}[b]{0.32\linewidth}\centering
\begin{tikzpicture}[scale=0.55,line width=.3pt]
\filldraw[fill=cubeW] (0,-1) rectangle +(1,1);
\filldraw[fill=cubeW] (1,-1) rectangle +(1,1);
\filldraw[fill=cubeG] (2,-1) rectangle +(1,1);
\filldraw[fill=cubeW] (0,-2) rectangle +(1,1);
\filldraw[fill=cubeW] (1,-2) rectangle +(1,1);
\filldraw[fill=cubeG] (2,-2) rectangle +(1,1);
\filldraw[fill=cubeW] (0,-3) rectangle +(1,1);
\filldraw[fill=cubeW] (1,-3) rectangle +(1,1);
\filldraw[fill=cubeG] (2,-3) rectangle +(1,1);
\filldraw[fill=cubeG] (0,-3.45) rectangle +(1,0.35);
\filldraw[fill=cubeW] (2,0.1) rectangle +(1,0.35);
\filldraw[fill=cubeO] (-0.45,-1) rectangle +(0.35,1);
\filldraw[fill=cubeR] (3.1,-3) rectangle +(0.35,1);
\filldraw[fill=cubeG] (1,-3.45) rectangle +(1,0.35);
\filldraw[fill=cubeB] (1,0.1) rectangle +(1,0.35);
\filldraw[fill=cubeO] (-0.45,-2) rectangle +(0.35,1);
\filldraw[fill=cubeR] (3.1,-2) rectangle +(0.35,1);
\filldraw[fill=cubeY] (2,-3.45) rectangle +(1,0.35);
\filldraw[fill=cubeB] (0,0.1) rectangle +(1,0.35);
\filldraw[fill=cubeO] (-0.45,-3) rectangle +(0.35,1);
\filldraw[fill=cubeR] (3.1,-1) rectangle +(0.35,1);
\end{tikzpicture}\\[2pt]
\small top view
\end{minipage}
  \caption{The cube of Figure~\ref{fig:pictures}, after the move
    R, in the three usual pictures.}
  \label{fig:alternatives}
\end{figure}
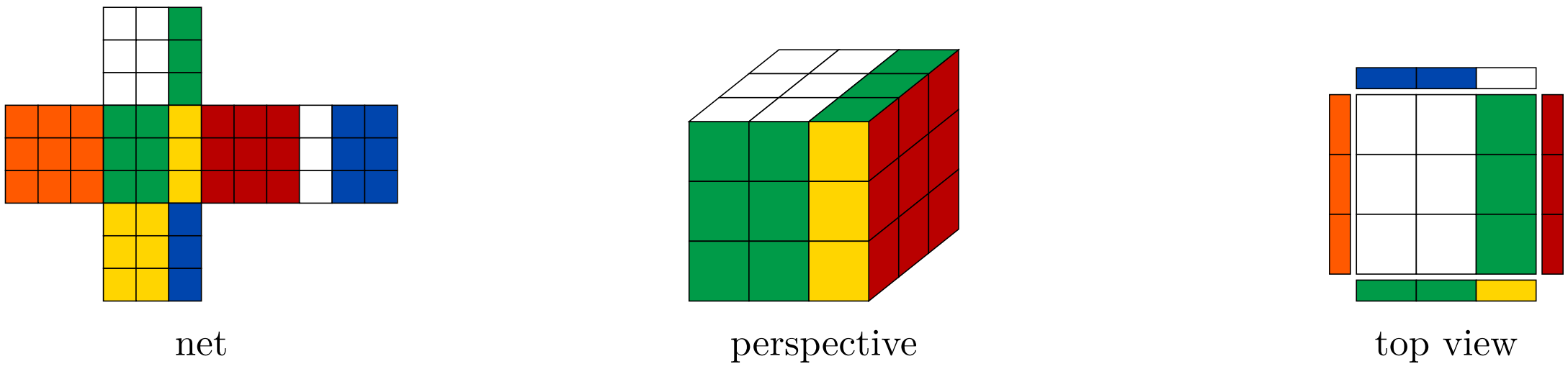

\paragraph{Alternatives.}
Three kinds of pictures are common; Figure~\ref{fig:alternatives}
draws the cube after the move R of Figure~\ref{fig:pictures}
in each of them.

\begin{itemize}
  \item The \emph{net} unfolds the six faces into a cross, usually
    with U above F, the row L, F, R, B, and D below F.  It shows
    all 54 stickers, but the stickers of a piece are next to each
    other only where two faces stay joined in the net.  A net of
    six faces keeps 5 of the 12 joints between faces, so 7 of the
    12 edges are split; in the usual layout 4 of the 8 corners are
    split too, two of them into three separate stickers.  The
    edge UB, for instance, has one sticker at the top of the
    picture and the other at its right end.
  \item A \emph{perspective} or isometric picture shows the cube
    as a solid, which is the most natural view, but it shows only
    three faces, 27 of the 54 stickers.  The other half must be
    shown in a second picture, or guessed.
  \item A \emph{top view} shows the U face and the stickers of the
    U layer on the four sides.  It is the usual picture in tables
    of OLL and PLL, but it only shows the last layer.
\end{itemize}

\paragraph{Advantages.}
Our picture combines what the alternatives offer separately.
\begin{itemize}
  \item \emph{All colours at once.}  Like the net, it shows the
    54 stickers in one picture, so a case of any step is shown
    completely, and the same picture serves for every step of
    every method.
  \item \emph{No separated pieces.}  The stickers of every corner
    and of every edge touch, with no line between them, so a
    piece reads as one object, as on the real cube.  The only
    face that is split is B, whose last column appears at the far
    left; but no piece is split.
  \item \emph{Shapes by type.}  Corners, edges and centres have
    different shapes.  Since a move never changes the type of a
    piece, the shapes never move: a move only recolours them.  A
    reader can tell at once which stickers form a piece, and
    whether it is a corner or an edge, and the round centres
    remind that the centres stay in place.
\end{itemize}
The price is that U and D are not drawn as $3\times3$ grids, so
their patterns, such as those of OLL, are less familiar than in a
top view, and the turns of U and D, and of B, move stickers along
a strip rather than around a square.

\section{Counting the moves of a method}
\label{sec:count}

\begin{definition}
  A \emph{method} is a sequence of steps $1,\dots,k$.  Let
  $G_0$ be the set of all states and $G_i$ the set of states in
  which steps $1,\dots,i$ are done, so $G_k$ is the solved cube.
  Step $i$ has a \emph{sub-state} $\sigma_i$, a function on
  $G_{i-1}$ that records the pieces it cares about, and a
  \emph{solver} that maps each value $v$ of $\sigma_i$ to a move
  sequence $M_i(v)$ such that $s\,M_i(\sigma_i(s))\in G_i$ for
  every $s\in G_{i-1}$.  The method solves $s$ by applying
  $M_1,\dots,M_k$ in turn, and its cost on $s$ is the sum of the
  lengths of the sequences.
\end{definition}

Our steps are of two kinds.  An \emph{intuitive} step, such as
the cross or a block, is solved optimally with the moves the
method allows: $M_i(v)$ is a shortest sequence from $v$ to the
goal of the step, found by a breadth first search over the
values of $\sigma_i$, and ties are broken by a fixed order of
the moves.  An \emph{algorithmic} step, such as OLL, applies an
AUF, one algorithm of a fixed table and, for the last step, a
final AUF; it takes the cheapest such combination.  The F2L
pairs of CFOP combine both kinds.  Note that we do not cancel
moves between consecutive steps.

The following condition says that a step can meet every one of
its sub-states, whatever the later steps will see.

\begin{definition}
  Step $i$ is \emph{independent} if for every $t\in G_i$ and
  every value $v$ of $\sigma_i$, the state $s=t\,M_i(v)^{-1}$ is
  in $G_{i-1}$ and $\sigma_i(s)=v$.
\end{definition}

\begin{theorem}\label{thm:sum}
  If all steps of a method are independent then the worst case
  of the method is the sum of the worst cases of its steps.  If
  moreover the scramble is uniformly random, every $\sigma_i$ is
  uniformly distributed over its values, and the average cost of
  the method is the sum of the averages of its steps.
\end{theorem}

\begin{proof}
  The cost of the method is never larger than the sum of the
  worst cases.  For the converse, let $v_i$ be a value where step
  $i$ is worst.  Let $t_k$ be the solved cube and, going
  backwards, $t_{i-1}=t_i\,M_i(v_i)^{-1}$.  By independence
  $t_{i-1}\in G_{i-1}$ and $\sigma_i(t_{i-1})=v_i$, so on the
  scramble $t_0$ step $i$ applies $M_i(v_i)$ and takes $t_{i-1}$
  to $t_i$.  The cost on $t_0$ is the sum of the worst cases.

  For the averages, fix $i$ and a value $v$.  The map
  $s\mapsto s\,M_i(v)$ is injective, and by independence it maps
  $\{s\in G_{i-1}:\sigma_i(s)=v\}$ onto $G_i$.  So every value of
  $\sigma_i$ is taken by exactly $|G_i|$ states of $G_{i-1}$,
  and every state of $G_i$ comes from exactly one state for each
  value.  Hence a uniform state of $G_{i-1}$ has a uniform
  sub-state and leads to a uniform state of $G_i$, and the claim
  follows by induction and linearity of expectation.
\end{proof}

Independence holds for a step that tracks a few pieces, brings
them to a single goal, and keeps the pieces of earlier steps in
place: then $M_i(v)^{-1}$ takes the goal back to $v$.  This
covers every step of CFOP and Petrus.  It fails for the end of
Roux, where the goals are sets (the corners only need to be
solved up to a turn of U, and the centres up to M2); there we
enumerate all the states of the last steps and compute the exact
cost of the sequence of steps (Section~\ref{sec:roux}).

\paragraph{Fixed choices.}
To make the methods deterministic we fix the colours and the
positions of the first pieces (no colour neutrality), the order
of the F2L slots, the algorithm of each case (the shortest one in
HTM among common published algorithms, their inverses and their
mirror images), and the tie breaking.  A real solver who chooses
well does better; our numbers are those of a solver who executes
the method faithfully and makes no clever choices.

\paragraph{Verification.}
The program checks every algorithm on a model of the cube: that
it keeps the pieces it must keep, which case it solves and that
the tables cover every case.  The model reproduces the sample
outputs of the MIUP problem.  For each method the program builds
the scramble of the proof of Theorem~\ref{thm:sum}, solves it
forwards with the method, and checks that it needs exactly the
claimed number of moves.

\section{The beginner's method}
\label{sec:beginner}

\begin{figure}[ht]
  \centering
  \input{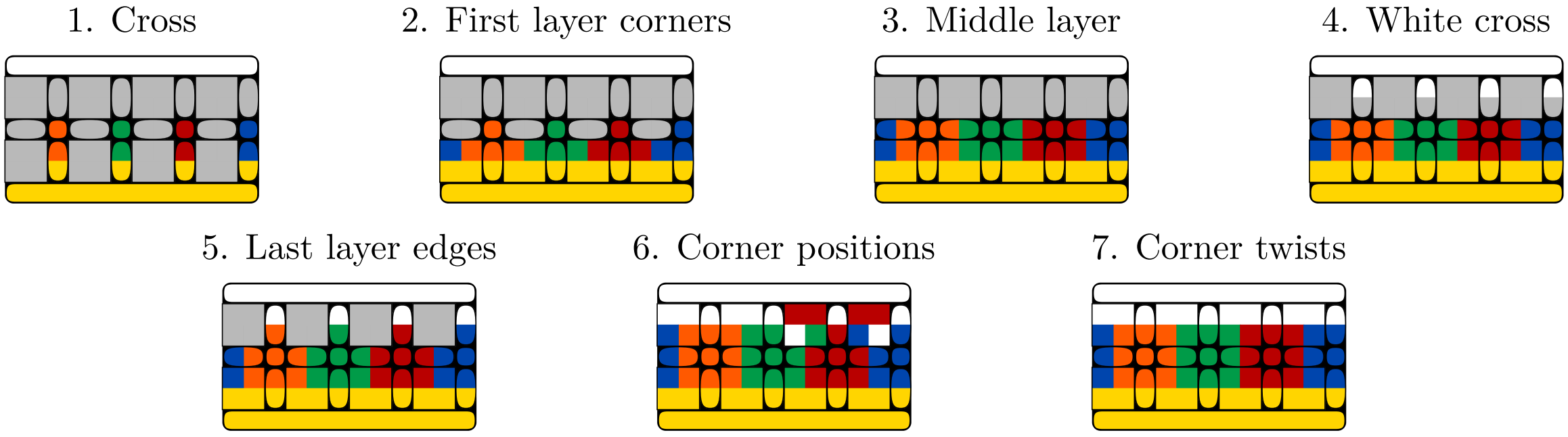}
  \caption{The goals of the seven steps of the beginner's method.
    Grey stickers do not matter yet.  The white cross only needs
    the white stickers of the last layer edges on top, wherever the
    edges are.  After step 6 the last corners are in their
    places but may still be twisted, as in the example shown.}
  \label{fig:beginner}
\end{figure}

The beginner's method solves the cube layer by layer, with a few
short algorithms that are easy to remember; versions differ in the
details~\cite{rubiks-guide}.  Many guides start on the white
face; to match the other methods we start on the yellow face, at
the bottom, and finish with the white face on top.
Figure~\ref{fig:beginner} shows the goals and
Table~\ref{tab:beginner} has the algorithms.

\begin{enumerate}
  \item \emph{Cross.}  Place the four yellow edges around the
    yellow centre, intuitively, as in CFOP.
  \item \emph{First layer corners.}  Bring a yellow corner above
    its slot, at UFR, and repeat \alg{R U R' U'} until the corner
    is solved: once, three or five times, depending on its twist
    (S1--S3).  These moves keep the cross.
  \item \emph{Middle layer.}  Bring an edge of the middle layer
    to UF, above the centre of its colour, and insert it to the
    right (S4) or to the left (S5).  These algorithms keep the
    first layer and the other middle edges.
  \item \emph{White cross.}  Flip the edges of the last layer
    with \alg{F R U R' U' F'} (S6), applied up to three times,
    with a turn of U in between.
  \item \emph{Last layer edges.}  Swap the edges UF and UL with
    \alg{R U R' U R U2 R' U} (S7), after a turn of U, until the
    four edges match their centres.
  \item \emph{Last layer corners, position.}  With a corner in
    its position at UFR, \alg{U R U' L' U R' U' L} cycles the
    other three (S8).
  \item \emph{Last layer corners, twist.}  Twist the corner at
    UFR with \alg{R' D' R D}, repeated until its white sticker
    is on top, turn U to bring the next corner to UFR, and repeat.
    The first two layers look scrambled in between, but they are
    restored when all the corners are twisted (S9 does it for two
    corners).
\end{enumerate}
The method needs many moves, but only seven short algorithms, and
each of them can be understood: most are commutators, or
conjugates of commutators, that move few pieces, and the
scrambled layers of step 7 come back because the twists of the
corners add up to a multiple of three.

{\renewcommand{\LTcap}{%
  \caption{The algorithms of the beginner's method.}\label{tab:beginner}\\}\input{}}VC
  {gen/algs-beginner}

\paragraph{Counting.} We make the method precise as follows.  The
cross is solved optimally, as in CFOP.  The corners of the first
layer are solved in the order DFR, DFL, DBL, DBR, and the edges of
the middle layer in the order FR, FL, BL, BR.  Each later step uses
only turns of U, which cost one move, and the algorithms of
Table~\ref{tab:beginner}, applied whole, as written, in any of the
four directions around the cube, so that \alg{R U R' U'} can work on
any slot; an algorithm may be used only when it keeps all the pieces
solved before.  So a corner stuck in another slot of the first layer
is taken out with \alg{R U R' U'} at that slot, and an edge stuck in
a wrong slot of the middle layer is taken out by inserting another
edge there.  For step~7 the unit is \alg{(R' D' R D)}$\times$2,
which twists the corner at UFR; step~6 cannot turn U, since that
would break the edges.  Each step takes the cheapest such sequence,
found by Dijkstra's algorithm over the positions of the pieces it
tracks: one corner or one edge, the pattern of the flipped edges,
the order of the four edges, the positions of the four corners and
their twists.  Moves are counted as the beginner executes them,
without cancelling.  In particular an algorithm is always
applied whole, so some of its turns of U may only move grey
stickers, as the first and last \alg{U'} of S2 do.  Every step
brings its pieces to a single goal and keeps the pieces solved
before, so it is independent and Theorem~\ref{thm:sum} applies.

\begin{table}[ht]
  \centering
  \begin{tabular}{@{}lrr@{}}
\toprule
Step & Worst & Mean \\
\midrule
Cross & 8 & 5.81 \\
Corner 1 (DFR) & 17 & 10.12 \\
Corner 2 (DFL) & 17 & 9.76 \\
Corner 3 (DBL) & 17 & 9.28 \\
Corner 4 (DBR) & 16 & 8.87 \\
Edge 1 (FR) & 17 & 11.62 \\
Edge 2 (FL) & 17 & 10.93 \\
Edge 3 (BL) & 17 & 10.00 \\
Edge 4 (BR) & 17 & 8.70 \\
White cross & 18 & 9.75 \\
Last layer edges & 17 & 8.71 \\
Corner positions & 16 & 12.00 \\
Corner twists & 52 & 34.96 \\
\textbf{Total} & 246 & 150.52 \\
\bottomrule
\end{tabular}

  \caption{The beginner's method: worst case and average number of
    moves (HTM) of each step.}
  \label{tab:steps-beginner}
\end{table}

Table~\ref{tab:steps-beginner} has the counts.  The method needs
at most \beginnerworst{} moves and \beginnermean{} on average,
about three times as many as the speedsolving methods.  The
costliest step is the twist of the last corners, up to 52 moves:
48 moves of \alg{R' D' R D}, for instance when three corners
each need it four times, and four turns of U.
The averages of the first layer corners and of the middle layer
edges go down from one step to the next because each solved
piece leaves fewer places for the next one.  The first corner may
be in any of the 8 corner places, the second in 7, and so on; the
places that disappear are the unsolved slots of the D layer, the
costliest ones, since a corner there must first be taken out.
The edges of the middle layer behave in the same way.

\section{CFOP}

\begin{figure}[ht]
  \centering
  \input{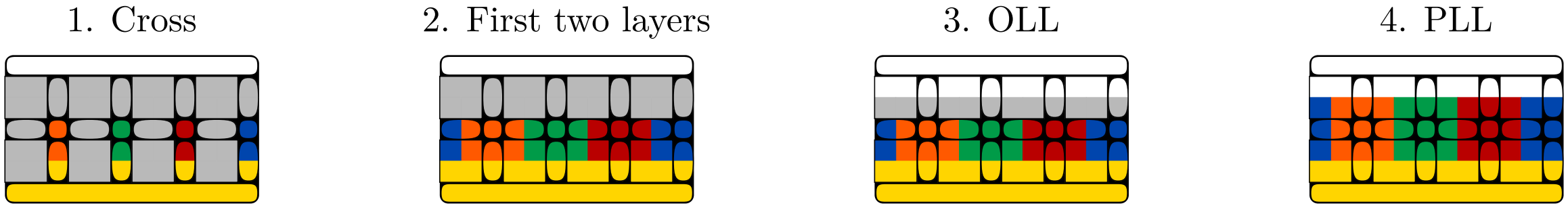}
  \caption{The goals of the four steps of CFOP.  After OLL only
    the white stickers of the last layer matter: they are all on
    top, wherever their pieces are.}
  \label{fig:cfop}
\end{figure}

CFOP solves the D layer edges first (the cross), then the first
two layers in four corner--edge pairs, and then the last layer in
two algorithms, one that orients its pieces (OLL) and one that
permutes them (PLL)~\cite{wiki-cfop}.  Figure~\ref{fig:cfop}
shows the goals.  We build the cross on the yellow face, so the
last layer is white.

\subsection{Cross}
Place the four D edges, solved optimally with all 18 face
moves.  There are $12\cdot11\cdot10\cdot9\cdot2^4=190\,080$
placements of the cross edges; the worst need 8 moves and the
average is 5.81, the values usually quoted for the cross.  The
cross has no table of algorithms: each placement is solved by a
shortest sequence, found by breadth first search.
Table~\ref{tab:cross} gives the number of placements that need
each number of moves, and its entries show, for each length, the
first placement in our order with that length and its solution.
Only the cross edges and the centres are shown.
\begin{center}
  \begin{tabular}{@{}lrrrrrrrrr@{}}
\toprule
Moves & 0 & 1 & 2 & 3 & 4 & 5 & 6 & 7 & 8 \\
\midrule
Placements & 1 & 15 & 158 & 1\,394 & 9\,809 & 46\,381 & 97\,254 &
  34\,966 & 102 \\
\bottomrule
\end{tabular}

\end{center}
{\renewcommand{\LTcap}{%
  \caption{Examples of the cross, one for each length.}\label{tab:cross}\\}\input{}}VC
  {gen/algs-cross}

\subsection{First two layers}
Solve the slots FR, FL, BL and BR in this order.  For each slot
we turn the cube so that the slot is at FR (free) and use
\begin{itemize}
  \item a turn of U, U2 or U$'$, costing one move;
  \item a trigger $X\,U^j X^{-1}$ that takes the pieces out of an
    unsolved slot, where $X$ is R, L$'$, L or R$'$ for the slots
    FR, FL, BL and BR and $j\in\{1,2,3\}$, costing three moves;
  \item the algorithm of Table~\ref{tab:f2l} for the case in which
    the corner and the edge are, when they are exactly in that
    case.
\end{itemize}
The step takes the cheapest combination, found by Dijkstra's
algorithm over the $24\times24$ placements of the pair.  The 41
cases are those where both pieces are in the U layer or in the
slot, up to a turn of U.  In Table~\ref{tab:f2l} the pair goes to
the FR slot and the cross is solved; the algorithms keep the
pieces of the other slots wherever they are, so they are grey.  No
algorithm starts or ends with a turn of U: the pair step adds the
turns of U it needs, and a turn of U after the pair is in its
slot would be wasted.
To find the case of a pair, turn U first, until its corner and
edge sit as in one of the pictures, and compare only those two
pieces.  That turn of U is a move of the step, and our counts
include it, though the lengths in the table do not.  The cases
are numbered as in the Speedsolving.com wiki~\cite{ss-f2l}, whose
case 37 is the solved pair, so it has no entry.
{\renewcommand{\LTcap}{%
  \caption{The 41 F2L cases.}\label{tab:f2l}\\}\input{}}VC
  {gen/algs-f2l}

\subsection{OLL and PLL}
One AUF and one of the 57 OLL algorithms of Table~\ref{tab:oll}
orient the last layer; then an AUF, one of the 21 PLL algorithms
of Table~\ref{tab:pll} and a final AUF solve the cube.  As for
F2L, turn U first, until the last layer looks like one of the
pictures; for PLL the final AUF then aligns the last layer with
the rest of the cube.  There are 216 orientation patterns and
288 permutations, and the program tries every combination for
each of them.  In Table~\ref{tab:oll} the white stickers of
the last layer are shown and the others are grey; the seven
cases marked $\dagger$ have all edges oriented, and they are the
OCLL cases used by Petrus.  The OLL cases are numbered and the PLL
cases named as in the Speedsolving.com wiki~\cite{ss-oll,ss-pll}.
{\renewcommand{\LTcap}{%
  \caption{The 57 OLL cases.}\label{tab:oll}\\}\input{}}VC
  {gen/algs-oll}
{\renewcommand{\LTcap}{%
  \caption{The 21 PLL cases.}\label{tab:pll}\\}\input{}}VC
  {gen/algs-pll}

\subsection{Counts}
\begin{table}[ht]
  \centering
  \begin{tabular}{@{}lrr@{}}
\toprule
Step & Worst & Mean \\
\midrule
Cross & 8 & 5.81 \\
Pair 1 (FR) & 11 & 7.84 \\
Pair 2 (FL) & 11 & 7.70 \\
Pair 3 (BL) & 11 & 7.57 \\
Pair 4 (BR) & 11 & 7.25 \\
OLL & 15 & 10.43 \\
PLL & 20 & 14.42 \\
\textbf{Total} & 87 & 61.03 \\
\bottomrule
\end{tabular}

  \caption{CFOP: worst case and average number of moves (HTM) of
    each step.}
  \label{tab:cfop}
\end{table}

Table~\ref{tab:cfop} has the counts.  Every F2L pair can need
11 moves, for instance when one of its pieces is stuck in another
slot.
The worst OLL is one AUF and a 14 move algorithm, and the worst
PLL is the F permutation, 18 moves, with an AUF on each side.

\section{Petrus}

\begin{figure}[ht]
  \centering
  \input{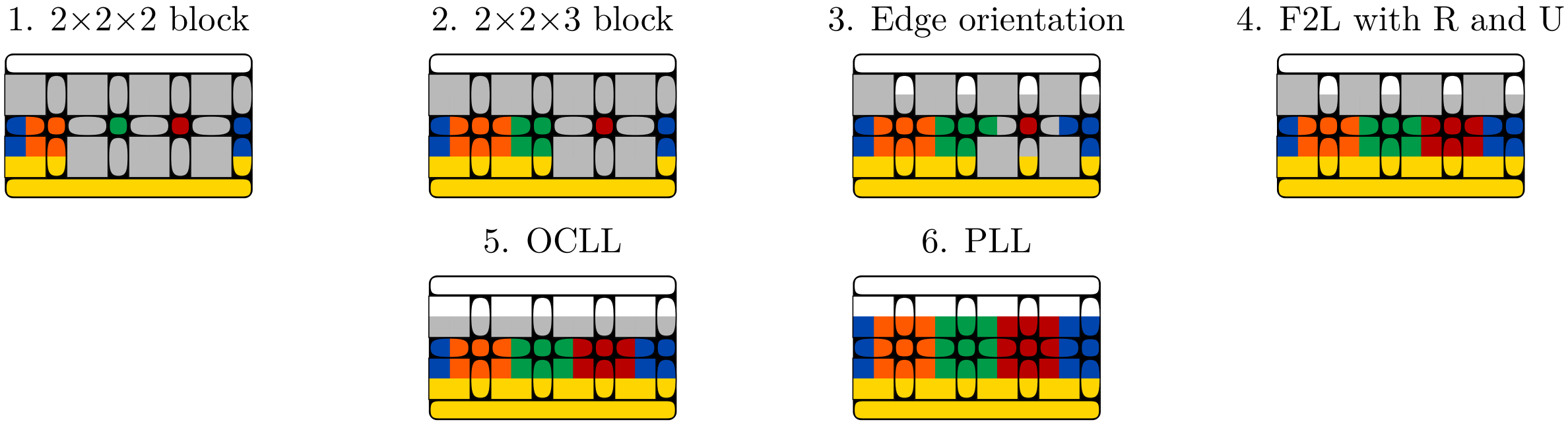}
  \caption{The goals of the six steps of Petrus.  After the edge
    orientation each edge outside the block shows only the sticker
    that tells its orientation: that sticker faces its own face or
    the opposite one, wherever the edge is.}
  \label{fig:petrus}
\end{figure}

Petrus builds a $2\times2\times2$ block, extends it to a
$2\times2\times3$ block, orients the remaining edges, so that the
first two layers can be finished by turning only two faces, R and
U in our orientation, and then solves the last
layer~\cite{petrus}.  Figure~\ref{fig:petrus}
shows the goals.

\paragraph{$2\times2\times2$ block (A).}
The corner DBL and the edges DL, DB and BL, solved optimally
with all face moves (253\,440 placements).

\paragraph{$2\times2\times3$ block (B).}
Add the corner DFL and the edges DF and FL with the moves R, U
and F, which do not touch the first block (6\,048 placements, all
reachable).

\paragraph{Edge orientation (E).}
Call an edge good when its U or D sticker, or for the edges of
the middle layer its F or B sticker, faces the U, D, F or B face
it should.  The moves R and U keep good edges good, F and B do
not.  This step makes all edges good with the moves R, U and F,
restoring the block; the search tracks the orientation of all 12
edges and the three pieces of the block that F moves.  There are
64 cases.

\paragraph{F2L with R and U (T).}
Place the corners DFR, DBR and the edges FR, BR, DR with R and U
only (56\,700 placements, all reachable).

\paragraph{Last layer.}
The edges of the last layer are already oriented, so one AUF and
one of the seven OCLL algorithms (marked $\dagger$ in
Table~\ref{tab:oll}) orient the corners, and PLL finishes as in
CFOP.  Larger last layer sets, such as ZBLL, are also used with
Petrus; Petrus himself solves the last layer in three steps
(position the corners, twist them, position the
edges)~\cite{petrus}.  OCLL and PLL is the choice of a solver who
also knows CFOP.

\paragraph{The steps solved by search.}
The four steps before the last layer are solved by breadth first
search, like the cross.  Table~\ref{tab:petrus-hist} counts the
cases of each step by the number of moves they need: placements
of the block pieces, and the $2^6$ orientations of the six edges
outside the $2{\times}2{\times}3$ block.  The entries of
Table~\ref{tab:petrus-search} show, for each step and each length,
the first case in our order with that length and its solution;
only the pieces that the step has solved, or will solve, are
shown.

\begin{table}[H]
  \centering
  \small
  \begin{tabular}{@{}rrrrr@{}}
\toprule
Moves & $2{\times}2{\times}2$ & $2{\times}2{\times}3$ & EO & F2L \\
\midrule
0 & 1 & 1 & 1 & 1 \\
1 & 9 & 3 &  & 3 \\
2 & 90 & 12 &  & 9 \\
3 & 852 & 66 & 6 & 27 \\
4 & 7\,169 & 262 & 13 & 73 \\
5 & 44\,182 & 975 & 12 & 215 \\
6 & 131\,636 & 2\,178 & 20 & 614 \\
7 & 68\,940 & 2\,052 & 5 & 1\,730 \\
8 & 561 & 484 &  & 4\,374 \\
9 &  & 15 & 5 & 9\,620 \\
10 &  &  & 2 & 17\,082 \\
11 &  &  &  & 17\,005 \\
12 &  &  &  & 5\,593 \\
13 &  &  &  & 344 \\
14 &  &  &  & 10 \\
\midrule
Total & 253\,440 & 6\,048 & 64 & 56\,700 \\
\bottomrule
\end{tabular}

  \caption{Petrus: number of cases of each step solved by search,
    by the number of moves they need.}
  \label{tab:petrus-hist}
\end{table}

\paragraph{$2{\times}2{\times}2$ block (A).}
{\renewcommand{\LTcap}{%
  \caption{Examples of the steps of Petrus solved
  by search, one for each length.}\label{tab:petrus-search}\\}\input{}}VC
  {gen/algs-petrus-a}
\paragraph{$2{\times}2{\times}3$ block (B).}
\begin{longtable}{@{}m{2.1cm}@{\hspace{5pt}}L{3.05cm}%
@{\hspace{10pt}}m{2.1cm}@{\hspace{5pt}}L{3.05cm}%
@{\hspace{10pt}}m{2.1cm}@{\hspace{5pt}}L{3.05cm}@{}}\LTcap
\cubeflat[scale=.92]{%
XXXXWXOOXXXYOOYOOXGGXGGXXXXXXXXRXXXXXXXXBBXBBXXXYYXYYX} &
\textbf{B1}\hfill 1 move\newline
\small \texttt{F'} &
\cubeflat[scale=.92]{%
XXGXWGXYXXXXOOXOOXXGXXGXXXXXOOXRXXXXYXXXBBXBBXXXYYXYYX} &
\textbf{B2}\hfill 2 moves\newline
\small \texttt{R' F2} &
\cubeflat[scale=.92]{%
GGXXWYXXXYXXOOXOOXXXXXGXXXXXGXXRXXXXXOOXBBXBBXXXYYXYYX} &
\textbf{B3}\hfill 3 moves\newline
\small \texttt{U R' F2} \\ \addlinespace[7pt]
\cubeflat[scale=.92]{%
XGXYWXYXXXGGOOXOOXOXXXGXXXXXXXXRXXXXXOXXBBXBBXXXYYXYYX} &
\textbf{B4}\hfill 4 moves\newline
\small \texttt{U R' U2 F2} &
\cubeflat[scale=.92]{%
GGXYWXXXXYGXOOXOOXXXXXGXXXXXXXXRXXXXXOOXBBXBBXXXYYXYYX} &
\textbf{B5}\hfill 5 moves\newline
\small \texttt{U R U2 R2 F2} &
\cubeflat[scale=.92]{%
XGYYWXXXXXGXOOXOOXXXXXGXXXXXXGXRXXXXOOXXBBXBBXXXYYXYYX} &
\textbf{B6}\hfill 6 moves\newline
\small \texttt{R2 F2 U R' U2 F2} \\ \addlinespace[7pt]
\cubeflat[scale=.92]{%
YGXYWXXXXOGXOOXOOXXXXXGXXXXXXXXRXXXXXOGXBBXBBXXXYYXYYX} &
\textbf{B7}\hfill 7 moves\newline
\small \texttt{U R2 U' F2 R U' F2} &
\cubeflat[scale=.92]{%
OGXYWXXXXGGXOOXOOXXXXXGXXXXXXXXRXXXXXOYXBBXBBXXXYYXYYX} &
\textbf{B8}\hfill 8 moves\newline
\small \texttt{U R2 F2 U' F U' R F2} &
\cubeflat[scale=.92]{%
YGXGWXXXXOOXOOXOOXXXXXGXXXXXXXXRXXXXXYGXBBXBBXXXYYXYYX} &
\textbf{B9}\hfill 9 moves\newline
\small \texttt{U R U R F2 R2 F R' F} \\ \addlinespace[7pt]
\end{longtable}

\paragraph{Edge orientation (E).}
\begin{longtable}{@{}m{2.1cm}@{\hspace{5pt}}L{3.05cm}%
@{\hspace{10pt}}m{2.1cm}@{\hspace{5pt}}L{3.05cm}%
@{\hspace{10pt}}m{2.1cm}@{\hspace{5pt}}L{3.05cm}@{}}\LTcap
\cubeflat[scale=.92]{%
XWXWWGXRXXOXOOOOOOXYXGGGGGXXWXRRRXRXXBXWBBXBBYYXYYBYYX} &
\textbf{E3}\hfill 3 moves\newline
\small \texttt{F R' F'} &
\cubeflat[scale=.92]{%
XWXRWWXGXXYXOOOOOOXWXGGGGGXXBXRRRXRXXOXWBBXBBYYXYYBYYX} &
\textbf{E4}\hfill 4 moves\newline
\small \texttt{U' F R' F'} &
\cubeflat[scale=.92]{%
XRXWWWXRXXOXOOOOOOXGXGGYGGXXGXRRBXRXXWXWBBXBBYYXYYBYYX} &
\textbf{E5}\hfill 5 moves\newline
\small \texttt{U R' F' U' F} \\ \addlinespace[7pt]
\cubeflat[scale=.92]{%
XRXGWBXRXXWXOOOOOOXYXGGBGGXXWXRROXRXXGXWBBXBBYYXYYWYYX} &
\textbf{E6}\hfill 6 moves\newline
\small \texttt{R' F' U2 F2 R' F'} &
\cubeflat[scale=.92]{%
XRXRWGXBXXGXOOOOOOXRXGGYGGXXWXRRWXBXXWXOBBXBBYYXYYWYYX} &
\textbf{E7}\hfill 7 moves\newline
\small \texttt{R2 U2 F' U F2 R F'} &
\cubeflat[scale=.92]{%
XRXRWGXRXXWXOOOOOOXYXGGRGGXXWXBRWXBXXGXOBBXBBYYXYYWYYX} &
\textbf{E9}\hfill 9 moves\newline
\small \texttt{F R2 F2 U2 F U F R F'} \\ \addlinespace[7pt]
\cubeflat[scale=.92]{%
XRXRWGXBXXWXOOOOOOXWXGGYGGXXWXRRWXBXXGXOBBXBBYYXYYRYYX} &
\textbf{E10}\hfill 10 moves\newline
\small \texttt{R F R F2 U2 F U F R F'} &
& &
& \\ \addlinespace[7pt]
\end{longtable}

\paragraph{F2L in $\langle R,U\rangle$ (T).}
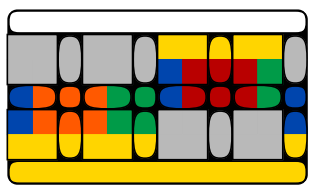
\begin{longtable}{@{}m{2.1cm}@{\hspace{5pt}}L{3.05cm}%
@{\hspace{10pt}}m{2.1cm}@{\hspace{5pt}}L{3.05cm}%
@{\hspace{10pt}}m{2.1cm}@{\hspace{5pt}}L{3.05cm}@{}}\LTcap
\cubeflat[scale=.92]{%
XXYXWYXXYXXXOOOOOOXXBGGBGGXRRRRRRXXXGXXGBBXBBYYXYYXYYX} &
\textbf{T1}\hfill 1 move\newline
\small \texttt{R2} &
\cubeflat[scale=.92]{%
YYYXWXXXXGXXOOOOOOXXXGGBGGXXXBRRRXXXRRRGBBXBBYYXYYXYYX} &
\textbf{T2}\hfill 2 moves\newline
\small \texttt{U R2} &
\cubeflat[scale=.92]{%
YYXXWBXXXGXXOOOOOOXXXGGXGGXXRXXRXXRBXRRXBBYBBYYXYYGYYR} &
\textbf{T3}\hfill 3 moves\newline
\small \texttt{R' U R2} \\ \addlinespace[7pt]
\cubeflat[scale=.92]{%
YYXBWXBXXGRROOOOOOYXXGGXGGXXXXXRRXXXXRRGBBXBBYYXYYXYYX} &
\textbf{T4}\hfill 4 moves\newline
\small \texttt{U R U R} &
\cubeflat[scale=.92]{%
YYXBWGBXXGRROOOOOOYXXGGXGGXXRXXRXXXXXRRXBBXBBYYXYYXYYX} &
\textbf{T5}\hfill 5 moves\newline
\small \texttt{R U R U R} &
\cubeflat[scale=.92]{%
XYYBWGXXGXRXOOOOOOXXYGGXGGXRRBXRXXXXRRXXBBXBBYYXYYXYYX} &
\textbf{T6}\hfill 6 moves\newline
\small \texttt{U2 R' U' R' U' R'} \\ \addlinespace[7pt]
\cubeflat[scale=.92]{%
XYXBWGXXRXRXOOOOOOXXYGGXGGXBRXXRXXXYXRXXBBGBBYYXYYXYYR} &
\textbf{T7}\hfill 7 moves\newline
\small \texttt{R U2 R' U' R' U R'} &
\cubeflat[scale=.92]{%
YYXBWGXXXRRXOOOOOOXXXGGXGGYXRXXRXGXXXRBXBBXBBYYRYYXYYX} &
\textbf{T8}\hfill 8 moves\newline
\small \texttt{U2 R U R U R U R2} &
\cubeflat[scale=.92]{%
XYYBWGYXXXRROOOOOOGXXGGXGGXXRBXRXXXXRRXXBBXBBYYXYYXYYX} &
\textbf{T9}\hfill 9 moves\newline
\small \texttt{R U2 R U2 R2 U R' U' R'} \\ \addlinespace[7pt]
\cubeflat[scale=.92]{%
YYXBWGYXXRRROOOOOOGXXGGXGGXXRXXRXXXXXRBXBBXBBYYXYYXYYX} &
\textbf{T10}\hfill 10 moves\newline
\small \texttt{U' R' U' R U R U R U R2} &
\cubeflat[scale=.92]{%
YYYBWGXXXRRXOOOOOOXXXGGXGGXXRRXRXXXXGRBXBBXBBYYXYYXYYX} &
\textbf{T11}\hfill 11 moves\newline
\small \texttt{R' U R' U' R U' R2 U R U2 R} &
\cubeflat[scale=.92]{%
YYXBWGXXXRRXOOOOOOXXXGGXGGXXRXXRXXXRXRBXBBYBBYYXYYXYYG} &
\textbf{T12}\hfill 12 moves\newline
\small \texttt{U R U' R2 U' R' U R' U2 R2 U2 R'} \\ \addlinespace[7pt]
\cubeflat[scale=.92]{%
RYRBWGXXXYRXOOOOOOXXXGGXGGXXRYXRXXXXBRGXBBXBBYYXYYXYYX} &
\textbf{T13}\hfill 13 moves\newline
\small \texttt{R U' R' U R2 U2 R U2 R2 U R' U2 R'} &
\cubeflat[scale=.92]{%
BYXBWXYGXYRROOOOOOGRXGGXGGXXXXXRXXXXXRRXBBXBBYYXYYXYYX} &
\textbf{T14}\hfill 14 moves\newline
\small \texttt{U R U R2 U R2 U R' U R U2 R' U R2} &
& \\ \addlinespace[7pt]
\end{longtable}

\begin{table}[ht]
  \centering
  \begin{tabular}{@{}lrr@{}}
\toprule
Step & Worst & Mean \\
\midrule
$2{\times}2{\times}2$ block & 8 & 6.03 \\
$2{\times}2{\times}3$ block & 9 & 6.21 \\
Edge orientation & 10 & 5.47 \\
F2L in $\langle R,U\rangle$ & 14 & 10.03 \\
OCLL & 12 & 8.63 \\
PLL & 20 & 14.42 \\
\textbf{Total} & 73 & 50.80 \\
\bottomrule
\end{tabular}

  \caption{Petrus: worst case and average number of moves (HTM)
    of each step.}
  \label{tab:petrus}
\end{table}

Table~\ref{tab:petrus} has the counts.

\section{Roux}
\label{sec:roux}

\begin{figure}[ht]
  \centering
  \input{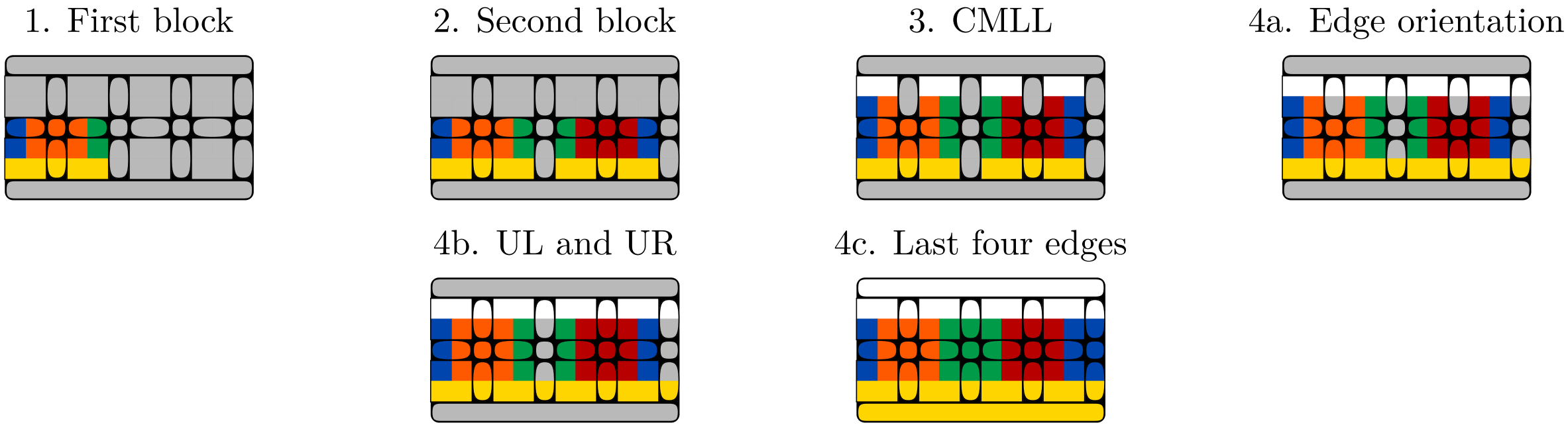}
  \caption{The goals of the steps of Roux, with the last six
    edges in three sub-steps.  CMLL solves the corners up to a turn
    of U.  After 4a each of the six edges shows only its U or D
    sticker, which faces U or D wherever the edge is; the centres
    U and D may still be swapped.}
  \label{fig:roux}
\end{figure}

Roux builds a $1\times2\times3$ block on the left, a second one
on the right, solves the four corners of the U layer with one
algorithm (CMLL), and finishes the six remaining edges and the
centres with M and U moves (LSE)~\cite{history-roux}.
Figure~\ref{fig:roux} shows the goals.

\paragraph{First block (L).}
The corners DFL, DBL and the edges DL, FL, BL, attached to the L
centre.  Since M moves turn the centres U, F, D and B, the block
may be built in any of its four positions around the L centre;
a rotation x$^j$ then brings it to the bottom.  Solved optimally
with all face moves and M (5\,322\,240 placements).

\paragraph{Second block (R).}
The corners DFR, DBR and the edges DR, FR, BR, with the moves R,
r, U and M, which keep the first block (1\,088\,640 placements,
all reachable).

\paragraph{CMLL.}
One AUF and one of the 42 algorithms of Table~\ref{tab:cmll}
solve the corners of the U layer, up to a turn of U, keeping
both blocks.  The algorithms may scramble the edges and centres
of the last six edges.  Only the corners of the last layer and
the two blocks are shown.  The cases are named as in
SpeedCubeDB~\cite{scdb-cmll}: the set, from the orientation of
the corners, then the pattern of their permutation.
{\renewcommand{\LTcap}{%
  \caption{The 42 CMLL cases.}\label{tab:cmll}\\}\input{}}VC
  {gen/algs-cmll}

\paragraph{Last six edges.}
With M and U moves only, solve
\begin{itemize}
  \item[4a.] the orientation of the six edges, with the centres U
    and D on the top or the bottom (M);
  \item[4b.] the edges UL and UR, with the corners aligned (N);
  \item[4c.] the last four edges and the centres (Q).
\end{itemize}
Each sub-step is solved optimally.  The states of the last six
edges are the placements of the six edges, the centres and the
turn of the U layer: $6!\cdot2^5\cdot4\cdot4/2=184\,320$, all
reachable.

\paragraph{The steps solved by search.}
The two blocks and the three LSE steps are solved by breadth
first search, in HTM; Table~\ref{tab:roux-hist} counts their
cases by length.  The first block counts as solved in any of its
four positions around the L face, which is why four placements
need no move.  The LSE columns count states of the last six
edges, the centres and the offset of the U layer: all $184\,320$
for 4a, those with the edges oriented for 4b, and those with UL
and UR also solved for 4c.  These are counts of states, not the
distribution that a scramble produces, which we compute below.
The entries of Table~\ref{tab:roux-search} are as for Petrus.

\begin{table}[H]
  \centering
  \small
  \begin{tabular}{@{}rrrrrr@{}}
\toprule
Moves & First & Second & 4a & 4b & 4c \\
\midrule
0 & 4 & 1 & 2\,880 & 24 & 1 \\
1 & 36 & 3 &  & 72 &  \\
2 & 376 & 9 & 2\,880 &  & 1 \\
3 & 3\,976 & 45 & 2\,880 & 48 &  \\
4 & 37\,140 & 181 &  & 144 & 1 \\
5 & 289\,044 & 819 & 8\,640 &  &  \\
6 & 1\,495\,720 & 3\,242 & 17\,280 & 336 & 9 \\
7 & 2\,885\,332 & 13\,465 &  & 720 &  \\
8 & 609\,716 & 49\,426 & 40\,320 &  & 10 \\
9 & 896 & 163\,856 & 28\,800 & 576 &  \\
10 &  & 360\,398 &  & 960 & 1 \\
11 &  & 384\,607 & 51\,840 &  &  \\
12 &  & 107\,119 & 11\,520 &  & 1 \\
13 &  & 5\,430 &  &  &  \\
14 &  & 39 & 11\,520 &  &  \\
15 &  &  & 2\,880 &  &  \\
16 &  &  &  &  &  \\
17 &  &  & 2\,880 &  &  \\
\midrule
Total & 5\,322\,240 & 1\,088\,640 & 184\,320 & 2\,880 & 24 \\
\bottomrule
\end{tabular}

  \caption{Roux: number of cases of each step solved by search,
    by the number of moves they need (HTM).}
  \label{tab:roux-hist}
\end{table}

\paragraph{First block (L).}
{\renewcommand{\LTcap}{%
  \caption{Examples of the steps of Roux solved
  by search, one for each length.}\label{tab:roux-search}\\}\input{}}VC
  {gen/algs-roux-l}
\paragraph{Second block (R).}
\begin{longtable}{@{}m{2.1cm}@{\hspace{5pt}}L{3.05cm}%
@{\hspace{10pt}}m{2.1cm}@{\hspace{5pt}}L{3.05cm}%
@{\hspace{10pt}}m{2.1cm}@{\hspace{5pt}}L{3.05cm}@{}}\LTcap
\cubeflat[scale=.92]{%
XXYXWYXXYXXXOOOOOOXXBGGBGXXRRRRRRXXXGXXGBBXXBYXXYYXYXX} &
\textbf{R1}\hfill 1 move\newline
\small \texttt{R2} &
\cubeflat[scale=.92]{%
YXXYWXYXXRRROOOOOOGXXGGBGXXXXXRRRXXXXXBGBBXXBYXXYYXYXX} &
\textbf{R2}\hfill 2 moves\newline
\small \texttt{U2 R2} &
\cubeflat[scale=.92]{%
YXXYWBYXXRRROOOOOOGXXGGXGXXXRXXRXXRXXXBXBBXXBYXXYYGYXX} &
\textbf{R3}\hfill 3 moves\newline
\small \texttt{R' U2 R2} \\ \addlinespace[7pt]
\cubeflat[scale=.92]{%
YXXYWGXXGRRXOOOOOOXXYGGBGXXRRXRRXXXXXXBXBBXXBYXXYYXYXX} &
\textbf{R4}\hfill 4 moves\newline
\small \texttt{U2 R' U2 R'} &
\cubeflat[scale=.92]{%
YXYYWBXXXRRXOOOOOOXXXGGXGXXXRRXRRXXXGXBGBBXXBYXXYYXYXX} &
\textbf{R5}\hfill 5 moves\newline
\small \texttt{R' U2 R' U2 R'} &
\cubeflat[scale=.92]{%
YXYGWYXXXRRXOOOOOOXXXGGBGXXXRRRRXXXXGXBXBBXXBYXXYYXYXX} &
\textbf{R6}\hfill 6 moves\newline
\small \texttt{U2 R U2 R U2 R} \\ \addlinespace[7pt]
\cubeflat[scale=.92]{%
YBYXWYXXXRXXOOOOOOXXXGGXGXXXRRXRRXXXGRBGBBXXBYXXYYXYXX} &
\textbf{R7}\hfill 7 moves\newline
\small \texttt{r U2 R U' r' U R} &
\cubeflat[scale=.92]{%
YBYGYYXXXRRXOOOOOOXXXGBXGXXXRRXRXXXXGRBXGBXXBYXXYWXYXX} &
\textbf{R8}\hfill 8 moves\newline
\small \texttt{U2 r U2 r2 U r' U R} &
\cubeflat[scale=.92]{%
YBYYGXXRXRRXOOOOOOXGXGYXGXXXXRXRXXXXGRBXWBXXBYXXYBXYXX} &
\textbf{R9}\hfill 9 moves\newline
\small \texttt{R2 U r' U r' U' r U R2} \\ \addlinespace[7pt]
\cubeflat[scale=.92]{%
YBYGWXXYXRRXOOOOOOXRXGGXGXXXXRXRXXXXGRBXBBXXBYXXYYXYXX} &
\textbf{R10}\hfill 10 moves\newline
\small \texttt{U2 R' r2 U R2 r2 U R U2 R} &
\cubeflat[scale=.92]{%
YBYGWXXRXRRXOOOOOOXYXGGXGXXXXRXRXXXXGRBXBBXXBYXXYYXYXX} &
\textbf{R11}\hfill 11 moves\newline
\small \texttt{U2 r U' R2 r2 U' r2 U r' U R} &
\cubeflat[scale=.92]{%
YBYGWXXXXRRXOOOOOOXXXGGXGYXXXRXRXXXXGRBXBBXXBYRXYYXYXX} &
\textbf{R12}\hfill 12 moves\newline
\small \texttt{R U' r U' R U R' r' U' R2 U' R} \\ \addlinespace[7pt]
\cubeflat[scale=.92]{%
YBYRWXXXXRYXOOOOOOXXXGGXGXXXXRXRGXXXGRBRBBXXBYXXYYXYXX} &
\textbf{R13}\hfill 13 moves\newline
\small \texttt{R U R2 U2 R U r' U' r' U2 r2 U R2} &
\cubeflat[scale=.92]{%
YXXXGXXXXRXXOOOOOOXXXGYRGXGXXXGRYRBXXXBRWBXXBYXYYBRYXX} &
\textbf{R14}\hfill 14 moves\newline
\small \texttt{R U R r2 U' r' U2 R2 U' r U r U R} &
& \\ \addlinespace[7pt]
\end{longtable}

\paragraph{LSE 4a: orient the edges (M).}
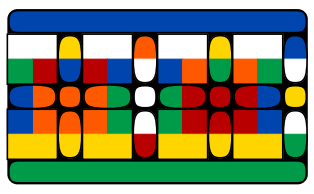
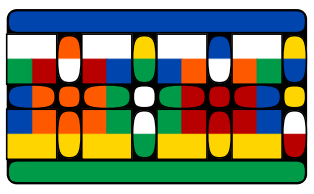
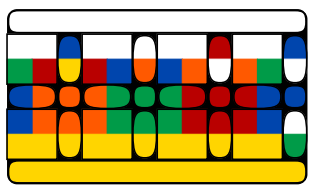
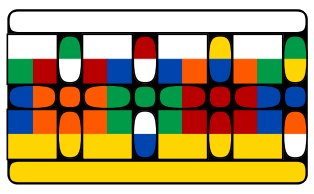
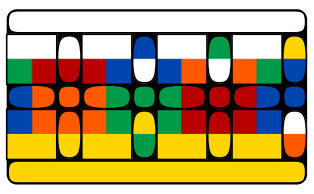
\begin{longtable}{@{}m{2.1cm}@{\hspace{5pt}}L{3.05cm}%
@{\hspace{10pt}}m{2.1cm}@{\hspace{5pt}}L{3.05cm}%
@{\hspace{10pt}}m{2.1cm}@{\hspace{5pt}}L{3.05cm}@{}}\LTcap
\cubeflat[scale=.92]{%
WBWYBYWOWRBROOOOOOBWBGWGGWGOGORRRRRRGWGBYBBWBYRYYGYYGY} &
\textbf{M2}\hfill 2 moves\newline
\small \texttt{M} &
\cubeflat[scale=.92]{%
WYWOBBWYWRWROOOOOOBGBGWGGWGOWORRRRRRGBGBYBBWBYGYYGYYRY} &
\textbf{M3}\hfill 3 moves\newline
\small \texttt{U M} &
\cubeflat[scale=.92]{%
WBWBWRWWWRYROOOOOOBOBGGGGGGOWORRRRRRGWGBBBBWBYYYYYYYGY} &
\textbf{M5}\hfill 5 moves\newline
\small \texttt{M U M} \\ \addlinespace[7pt]
\cubeflat[scale=.92]{%
WGWGWYWRWRWROOOOOOBWBGGGGWGOBORRRRRRGYGBBBBOBYBYYYYYWY} &
\textbf{M6}\hfill 6 moves\newline
\small \texttt{U' M' U M} &
\cubeflat[scale=.92]{%
WYWWWGWBWRRROOOOOOBWBGGGGYGOWORRRRRRGBGBBBBWBYGYYYYYOY} &
\textbf{M8}\hfill 8 moves\newline
\small \texttt{M2 U' M U M} &
\cubeflat[scale=.92]{%
WYWOBGWRWRWROOOOOOBWBGWGGWGOWORRRRRRGBGBYBBGBYBYYGYYYY} &
\textbf{M9}\hfill 9 moves\newline
\small \texttt{U2 M U2 M' U M} \\ \addlinespace[7pt]
\cubeflat[scale=.92]{%
WYWYWWWRWRGROOOOOOBWBGGGGOGOBORRRRRRGBGBBBBWBYWYYYYYGY} &
\textbf{M11}\hfill 11 moves\newline
\small \texttt{M U M' U M U M} &
\cubeflat[scale=.92]{%
WYWWWWWRWRGROOOOOOBWBGGGGYGOBORRRRRRGBGBBBBOBYGYYYYYWY} &
\textbf{M12}\hfill 12 moves\newline
\small \texttt{U M U M U2 M' U M} &
\cubeflat[scale=.92]{%
WYWYBWWWWRGROOOOOOBGBGWGGBGORORRRRRRGBGBYBBOBYWYYGYYWY} &
\textbf{M14}\hfill 14 moves\newline
\small \texttt{M U M U2 M U2 M' U M} \\ \addlinespace[7pt]
\cubeflat[scale=.92]{%
WYWBBOWWWRWROOOOOOBRBGWGGGGOWORRRRRRGBGBYBBGBYWYYGYYYY} &
\textbf{M15}\hfill 15 moves\newline
\small \texttt{U M U M' U M U2 M U M} &
\cubeflat[scale=.92]{%
WGWBWBWGWRYROOOOOOBYBGGGGWGOWORRRRRRGWGBBBBWBYRYYYYYOY} &
\textbf{M17}\hfill 17 moves\newline
\small \texttt{M U M U M' U M U2 M U M} &
& \\ \addlinespace[7pt]
\end{longtable}

\paragraph{LSE 4b: UL and UR (N).}
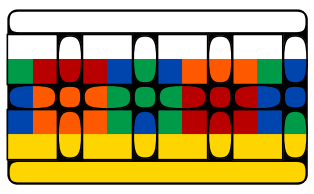
\begin{longtable}{@{}m{2.1cm}@{\hspace{5pt}}L{3.05cm}%
@{\hspace{10pt}}m{2.1cm}@{\hspace{5pt}}L{3.05cm}%
@{\hspace{10pt}}m{2.1cm}@{\hspace{5pt}}L{3.05cm}@{}}\LTcap
\cubeflat[scale=.92]{%
WWWWWWWWWRRROOOOOOBGBGGGGBGOOORRRRRRGBGBBBBGBYYYYYYYYY} &
\textbf{N1}\hfill 1 move\newline
\small \texttt{U2} &
\cubeflat[scale=.92]{%
WWWYWYWWWBBBOOOOOOOBOGGGGRGGGGRRRRRRRGRBBBBOBYWYYYYYWY} &
\textbf{N3}\hfill 3 moves\newline
\small \texttt{M2 U} &
\cubeflat[scale=.92]{%
WYWWWWWYWRBROOOOOOBGBGGGGRGOGORRRRRRGBGBBBBOBYWYYYYYWY} &
\textbf{N4}\hfill 4 moves\newline
\small \texttt{U M2 U} \\ \addlinespace[7pt]
\cubeflat[scale=.92]{%
WWWYWYWWWRBROOOOOOBOBGGGGBGOGORRRRRRGRGBBBBGBYWYYYYYWY} &
\textbf{N6}\hfill 6 moves\newline
\small \texttt{M2 U M2 U} &
\cubeflat[scale=.92]{%
WYWWWWWYWRRROOOOOOBGBGGGGOGOGORRRRRRGBGBBBBBBYWYYYYYWY} &
\textbf{N7}\hfill 7 moves\newline
\small \texttt{U M U2 M U'} &
\cubeflat[scale=.92]{%
WYWYWWWWWRGROOOOOOBRBGGGGGGOOORRRRRRGBGBBBBBBYWYYYYYWY} &
\textbf{N9}\hfill 9 moves\newline
\small \texttt{M2 U M' U2 M' U'} \\ \addlinespace[7pt]
\cubeflat[scale=.92]{%
WYWWWWWWWRBROOOOOOBRBGGGGOGOGORRRRRRGBGBBBBGBYWYYYYYYY} &
\textbf{N10}\hfill 10 moves\newline
\small \texttt{U2 M U2 M' U' M2 U'} &
& &
& \\ \addlinespace[7pt]
\end{longtable}

\paragraph{LSE 4c: the last four edges (Q).}
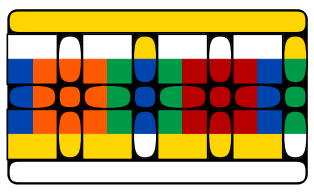
\begin{longtable}{@{}m{2.1cm}@{\hspace{5pt}}L{3.05cm}%
@{\hspace{10pt}}m{2.1cm}@{\hspace{5pt}}L{3.05cm}%
@{\hspace{10pt}}m{2.1cm}@{\hspace{5pt}}L{3.05cm}@{}}\LTcap
\cubeflat[scale=.92]{%
WYWWYWWYWOOOOOOOOOGBGGBGGBGRRRRRRRRRBGBBGBBGBYWYYWYYWY} &
\textbf{Q2}\hfill 2 moves\newline
\small \texttt{M2} &
\cubeflat[scale=.92]{%
WYWWYWWYWOOOOOOOOOGGGGBGGGGRRRRRRRRRBBBBGBBBBYWYYWYYWY} &
\textbf{Q4}\hfill 4 moves\newline
\small \texttt{U2 M2 U2} &
\cubeflat[scale=.92]{%
WYWWWWWWWOOOOOOOOOGBGGGGGGGRRRRRRRRRBBBBBBBGBYYYYYYYWY} &
\textbf{Q6}\hfill 6 moves\newline
\small \texttt{M U2 M' U2} \\ \addlinespace[7pt]
\cubeflat[scale=.92]{%
WYWWWWWYWOOOOOOOOOGGGGGGGGGRRRRRRRRRBBBBBBBBBYWYYYYYWY} &
\textbf{Q8}\hfill 8 moves\newline
\small \texttt{M U2 M2 U2 M} &
\cubeflat[scale=.92]{%
WYWWWWWYWOOOOOOOOOGBGGGGGBGRRRRRRRRRBGBBBBBGBYWYYYYYWY} &
\textbf{Q10}\hfill 10 moves\newline
\small \texttt{U2 M U2 M2 U2 M U2} &
\cubeflat[scale=.92]{%
WWWWYWWWWOOOOOOOOOGGGGBGGGGRRRRRRRRRBBBBGBBBBYYYYWYYYY} &
\textbf{Q12}\hfill 12 moves\newline
\small \texttt{M U2 M2 U2 M U2 M2 U2} \\ \addlinespace[7pt]
\end{longtable}

\paragraph{Counts.}
The goals of 4a and 4b are sets, and CMLL leaves the corners
solved only up to a turn $u$ of U, which becomes part of the LSE
state.  So instead of Theorem~\ref{thm:sum} we compute, for every
LSE state, the exact cost of 4a, 4b and 4c in sequence, and for
each $u$ the worst and the mean of that cost over the LSE states
with that $u$.  The edges and centres after CMLL are uniform
given $u$, so the worst case of Roux is the worst first block
plus the worst second block plus the maximum over the CMLL cases
of the CMLL cost and the worst LSE for the $u$ it leaves; the
mean is computed in the same way.  The rows of
Table~\ref{tab:roux} for 4a, 4b and 4c give the worst and mean
of each sub-step over the states it receives.

\begin{table}[ht]
  \centering
  \begin{tabular}{@{}lrrrr@{}}
\toprule
& \multicolumn{2}{c}{HTM} & \multicolumn{2}{c}{STM} \\
\cmidrule(lr){2-3}\cmidrule(l){4-5}
Step & Worst & Mean & Worst & Mean \\
\midrule
First block & 9 & 6.70 & 9 & 6.53 \\
Second block & 14 & 10.27 & 14 & 9.96 \\
CMLL & 16 & 10.40 & 16 & 10.40 \\
LSE 4a: orient edges & 17 & 9.25 & 11 & 5.95 \\
LSE 4b: UL and UR & 10 & 7.86 & 7 & 5.46 \\
LSE 4c: last four edges & 12 & 6.75 & 8 & 4.38 \\
\textbf{Total} & 78 & 51.22 & 65 & 42.67 \\
\bottomrule
\end{tabular}

  \caption{Roux: worst case and average number of moves of each
    step, in HTM and STM.}
  \label{tab:roux}
\end{table}

\section{Choosing the colour}
\label{sec:colour}

Many solvers are \emph{colour neutral}: during inspection they
choose which colour to start with.  We model this as follows.
Holding the cube with another face down is a rotation, which
costs nothing, so the solver may run the method on any of the six
recoloured cubes, one for each bottom colour, with a fixed front
face for each.  The \emph{best colour} is the one that gives the
fewest moves in total.  With it the cost of a scramble is the
minimum of six method costs, so the theorem of
Section~\ref{sec:count} no longer applies, and we sample instead.
We solve \neutralsamples{} uniformly random scrambles with every
method in all 24 orientations; Table~\ref{tab:neutral} has the
averages.

\begin{table}[ht]
  \centering
  \begin{tabular}{@{}lrrrrr@{}}
\toprule
& & \multicolumn{2}{c}{Shortest first step} & \multicolumn{2}{c}{Best}
  \\
\cmidrule(lr){3-4}\cmidrule(l){5-6}
Method & Fixed & Mean & Right & 6 & 24 \\
\midrule
CFOP & 61.10 & 60.01 & 41\% & 54.42 & 50.09 \\
Petrus & 50.85 & 49.95 & 47\% & 44.74 & 40.41 \\
Roux (HTM) & 51.18 & 50.36 & 42\% & 44.47 & 40.35 \\
Roux (STM) & 42.63 & 41.82 & 44\% & 37.63 & 34.51 \\
\bottomrule
\end{tabular}

  \caption{Average number of moves on \neutralsamples{} random
    scrambles.  \emph{Fixed}: yellow bottom (the exact values
    are in Table~\ref{tab:summary}).  \emph{Shortest
    first step}: the colour whose first step (the cross, the
    $2{\times}2{\times}2$ block or the first block) is shortest,
    ties broken by a fixed order of the colours; \emph{Right} is
    how often the best colour has a shortest first step.
    \emph{Best}: the best of the 6 bottom colours,
    and of all 24 orientations.  The standard error of every
    mean is below 0.06.}
  \label{tab:neutral}
\end{table}

For the worst case with the best colour we only have bounds.  It
is at most the fixed colour worst case, and at least the largest
cost we found, by sampling and by a local search that applies
random pairs of moves and keeps the change when the best colour
does not get cheaper (Table~\ref{tab:summary}).  The gap is
large, and we do not know where in it the true value lies.

\paragraph{Is there a simple rule?}
The rule that inspection supports best is to pick the colour with
the shortest first step.  Table~\ref{tab:neutral} shows that it
recovers only a small part of the gain of the best colour.
Table~\ref{tab:neutral-cfop} explains why, for CFOP: the best
colour has a cross that is only slightly shorter than average;
its gain is spread over all steps and is largest in the last
layer, which cannot be seen during inspection.  Choosing the
colour by the moves up to a later step (the \emph{lookahead}
column) helps only gradually, and only knowing the whole solve
gives the full gain.  The same holds for Petrus and Roux.  So we
found no simple rule: a cheap first step is a weak predictor of a
cheap solve.

\begin{table}[ht]
  \centering
  \begin{tabular}{@{}lrrr@{}}
\toprule
Step & Fixed & Best & Lookahead \\
\midrule
Cross & 5.83 & 5.66 & 60.01 \\
Pair 1 (FR) & 7.83 & 7.20 & 58.72 \\
Pair 2 (FL) & 7.72 & 7.00 & 57.91 \\
Pair 3 (BL) & 7.57 & 6.87 & 57.27 \\
Pair 4 (BR) & 7.26 & 6.55 & 56.66 \\
OLL & 10.45 & 9.29 & 55.92 \\
PLL & 14.45 & 11.83 & 54.42 \\
\bottomrule
\end{tabular}

  \caption{CFOP on \neutralsamples{} random scrambles: average
    moves of each step with the yellow bottom (\emph{Fixed}) and
    with the best colour (\emph{Best}).  \emph{Lookahead}: the
    average total when the colour is chosen to minimise the moves
    up to and including that step; the last row is the best
    colour.}
  \label{tab:neutral-cfop}
\end{table}

\section{Discussion}

The four methods trade moves for things that are easier for a
person.  The beginner's method needs only seven short algorithms
and about three times as many moves as the others.  CFOP needs the
most algorithms, 119 in our version
(41 F2L, 57 OLL and 21 PLL; many solvers do F2L intuitively), and
the most moves of the three speedsolving methods; in exchange its
steps are easy to recognise and fast to execute.  Petrus needs few
algorithms, 28 in our version, and has the smallest worst case,
but its blocks and its edge orientation need more planning.  Roux
needs 42 CMLL algorithms and has the smallest average in STM, the
metric Roux solvers use; in HTM the averages of Petrus and Roux
are almost equal, because every M move counts twice.

Our counts are those of a solver who follows the method to the
letter.  Real solvers also save moves by choosing the order of
the F2L slots, by cancelling moves between steps, and by knowing
larger algorithm sets.  Each of these choices, like the choice of
the colour, replaces a fixed step by a minimum over several
options, and the worst case is no longer a sum.  It would be
interesting to know how much each choice saves in the worst
case, starting with the colour, where our bounds are far
apart.

The same program can count other methods, as long as each step
is a search over a few pieces or a table of algorithms.

\paragraph{Software.}
The code is at
\url{https://github.com/LuisRusso-INESC-ID/Rubicks-Count}.  It is
written in Python with NumPy; it checks the algorithms, computes
every number of this paper, builds the certificates, finds their
scrambles and generates the tables and pictures, in about a
minute.  The sampling of Section~\ref{sec:colour} takes about
11 minutes on 8 cores.  It also writes a web page with the
picture of the cube, where the faces can be turned and every case
of the tables and every certificate can be loaded and applied
move by move:
\begin{center}
  \url{https://luisrusso-inesc-id.github.io/Rubicks-Count/web/}
\end{center}

\section*{Funding}
{\sloppy
Work supported by national funds through Funda\c{c}\~{a}o para a
Ci\^{e}ncia e a Tecnologia, I.P. (FCT) under projects
UID/50021/2025 (DOI: \url{https://doi.org/10.54499/UID/50021/2025})
and UID/PRR/50021/2025 (DOI:
\url{https://doi.org/10.54499/UID/PRR/50021/2025}).\par}

\section*{Data availability}
The code that checks the algorithms, computes every number of this
paper and generates its tables, pictures and certificates is
openly available at
\url{https://github.com/LuisRusso-INESC-ID/Rubicks-Count}.

\section*{Use of AI}
The software, the computations, the figures and drafts of the
text were produced with the assistance of Claude (Anthropic), an
AI system, under the author's direction.  The author checked the
results, revised the text and verified every reference, and takes
full responsibility for the content.

\appendix

\section{Worst case certificates}
\label{app:cert}

For each method, a scramble on which the method needs exactly its
worst case, with the solution of every step.  The scramble was
found with our implementation of Kociemba's two-phase
algorithm~\cite{kociemba}, which solves the certificate state in
a few moves; the scramble is the inverse of that solution.  When
the certificate leaves the centres turned, the scramble ends with
the rotation that turns them back.
\subsection*{Beginner's method, 246 moves (HTM)}
\noindent\begin{tabular}{@{}m{4.1cm}@{\hspace{12pt}}L{12.3cm}@{}}
\cubeflat[scale=1.8]{%
WGWYWOWBYBROOOGWGYGYGRGOBBYOYBGRWGOBOYRRBWYWGORRWYBRBR} &
Scramble (21 moves):
{\small\texttt{U R2 U L2 F2 D2 B2 U2 F2 U2 R2 F' L B2 U' L2 B F' R' B2
  U}}\par\medskip
\begin{tabularx}{\linewidth}{@{}lr>{\raggedright\arraybackslash}X@{}}
Cross & 8 & \small\texttt{U R B2 D' L2 F' L B} \\
Corner 1 (DFR) & 17 & \small\texttt{F U F' R U R' U' F U F' U' R U R'
  U'} \\
Corner 2 (DFL) & 17 & \small\texttt{L U L' F U F' U' L U L' U' F U F'
  U'} \\
Corner 3 (DBL) & 17 & \small\texttt{B U B' L U L' U' B U B' U' L U L'
  U'} \\
Corner 4 (DBR) & 16 & \small\texttt{B U B' U' B U B' U' B U B' U' B U
  B' U'} \\
Edge 1 (FR) & 17 & \small\texttt{U F U' F' U' L' U L U2 R U' R' U' F'
  U F} \\
Edge 2 (FL) & 17 & \small\texttt{U F U' F' U' L' U L U' F U' F' U' L'
  U L} \\
Edge 3 (BL) & 17 & \small\texttt{U L U' L' U' B' U B U' L U' L' U' B'
  U B} \\
Edge 4 (BR) & 17 & \small\texttt{U B U' B' U' R' U R U' B U' B' U' R'
  U R} \\
White cross & 18 & \small\texttt{F R U R' U' R U R' U' F' R B U B' U'
  R'} \\
Last layer edges & 17 & \small\texttt{U B U B' U B U2 B' U F U F' U F
  U2 F' U} \\
Corner positions & 16 & \small\texttt{U R U' L' U R' U' L U B U' F' U
  B' U' F} \\
Corner twists & 52 & \small\texttt{U R' D' R D R' D' R D R' D' R D R'
  D' R D U R' D' R D R' D' R D R' D' R D R' D' R D U R' D' R D R' D' R
  D R' D' R D R' D' R D U} \\
\end{tabularx}
\end{tabular}

\subsection*{CFOP, 87 moves (HTM)}
\noindent\begin{tabular}{@{}m{4.1cm}@{\hspace{12pt}}L{12.3cm}@{}}
\cubeflat[scale=1.8]{%
YGRYWOWBYBROWOWRBYGYGBGRRRGOYBBRRRWOWYOGBOBOWBWYOYGGGW} &
Scramble (20 moves):
{\small\texttt{B2 U' F2 U' B2 R2 U B2 L2 U B R' U2 L' F2 L2 U2 B D'
  F'}}\par\medskip
\begin{tabularx}{\linewidth}{@{}lr>{\raggedright\arraybackslash}X@{}}
Cross & 8 & \small\texttt{U R B2 D' L2 F' L B} \\
Pair 1 (FR) & 11 & \small\texttt{L' U L U2 R U R' U F' U' F} \\
Pair 2 (FL) & 11 & \small\texttt{B' U B U2 L' U2 L U' L' U L} \\
Pair 3 (BL) & 11 & \small\texttt{U R' U2 R L U2 L' U L U' L'} \\
Pair 4 (BR) & 11 & \small\texttt{U B U B' R' U R U2 B U B'} \\
OLL & 15 & \small\texttt{U r' U' r U' R' U R U' R' U R r' U r} \\
PLL & 20 & \small\texttt{U R' U' F' R U R' U' R' F R2 U' R' U' R U R'
  U R U} \\
\end{tabularx}
\end{tabular}

\subsection*{Petrus, 73 moves (HTM)}
\noindent\begin{tabular}{@{}m{4.1cm}@{\hspace{12pt}}L{12.3cm}@{}}
\cubeflat[scale=1.8]{%
BBRRWBYYBWWGGOGYBROBYRGGWYGOWGWROWROYOOGBYWOBBORRYYRWG} &
Scramble (21 moves):
{\small\texttt{D L2 B2 L2 U' F2 U' F2 U B U R' D' F D' F L F D' B2
  F2}}\par\medskip
\begin{tabularx}{\linewidth}{@{}lr>{\raggedright\arraybackslash}X@{}}
$2{\times}2{\times}2$ block & 8 & \small\texttt{U D R' U2 B R2 B2 D}
  \\
$2{\times}2{\times}3$ block & 9 & \small\texttt{U R U R F2 R2 F R' F}
  \\
Edge orientation & 10 & \small\texttt{R F R F2 U2 F U F R F'} \\
F2L in $\langle R,U\rangle$ & 14 & \small\texttt{U R U R2 U R2 U R' U
  R U2 R' U R2} \\
OCLL & 12 & \small\texttt{U R U2 R' U' R U R' U' R U' R'} \\
PLL & 20 & \small\texttt{U R' U' F' R U R' U' R' F R2 U' R' U' R U R'
  U R U} \\
\end{tabularx}
\end{tabular}

\subsection*{Roux, 78 moves (HTM)}
\noindent\begin{tabular}{@{}m{4.1cm}@{\hspace{12pt}}L{12.3cm}@{}}
\cubeflat[scale=1.8]{%
YBBOWYYWOBYGYOGBWROGGRGRGGGWBOWRWRBWWOOOBRBGRWOYBYRYYR} &
Scramble (21 moves):
{\small\texttt{D2 R2 D2 U' F2 D' F2 U' F2 U' F2 B R2 D R2 F' U' B L B'
  R2}}\par\medskip
\begin{tabularx}{\linewidth}{@{}lr>{\raggedright\arraybackslash}X@{}}
First block & 9 & \small\texttt{U L B' U2 D2 L B' L' B' x} \\
Second block & 14 & \small\texttt{R U R r2 U' r' U2 R2 U' r U r U R}
  \\
CMLL & 16 & \small\texttt{U R U2 R' U' R U R' U' R U R' U' R U' R'} \\
LSE 4a: orient edges & 17 & \small\texttt{M U M U M' U M U2 M U M} \\
LSE 4b: UL and UR & 10 & \small\texttt{U2 M U2 M' U' M2 U'} \\
LSE 4c: last four edges & 12 & \small\texttt{M U2 M2 U2 M U2 M2 U2} \\
\end{tabularx}
\end{tabular}

\subsection*{Roux, 65 moves (STM)}
\noindent\begin{tabular}{@{}m{4.1cm}@{\hspace{12pt}}L{12.3cm}@{}}
\cubeflat[scale=1.8]{%
YRGOWBYRBBBROOGGGBGYRWGYWBWYWWGRYBWROGOBBYGOOORROYRYWW} &
Scramble (21 moves):
{\small\texttt{B2 D L2 U2 B2 D' L2 R2 U' L2 R' B D U B' F' L2 U' L R
  U}}\par\medskip
\begin{tabularx}{\linewidth}{@{}lr>{\raggedright\arraybackslash}X@{}}
First block & 9 & \small\texttt{U D F L' B2 L B' L B x} \\
Second block & 14 & \small\texttt{R U r U' r2 U2 R2 r U' r2 U r U' R'}
  \\
CMLL & 16 & \small\texttt{U R U2 R' U' R U R' U' R U R' U' R U' R'} \\
LSE 4a: orient edges & 11 & \small\texttt{M U M U M' U M U2 M U M} \\
LSE 4b: UL and UR & 7 & \small\texttt{U2 M U2 M' U' M2 U'} \\
LSE 4c: last four edges & 8 & \small\texttt{M U2 M2 U2 M U2 M2 U2} \\
\end{tabularx}
\end{tabular}


\begin{thebibliography}{10}
\bibitem{demigod}
  A.~Merino and B.~Subercaseaux.
  \newblock A Demigod's number for the Rubik's Cube.
  \newblock In \emph{13th International Conference on Fun with
    Algorithms (FUN 2026)}, LIPIcs~366, article 31, 2026,
  \newblock \url{https://doi.org/10.4230/LIPIcs.FUN.2026.31}.
\bibitem{history-roux}
  M.~J. Straughan.
  \newblock Roux.
  \newblock \emph{Cubing History},
  \url{https://cubinghistory.com/3x3/Methods/Roux}, accessed
  December 2026.
\bibitem{kociemba}
  H.~Kociemba.
  \newblock Close to God's algorithm.
  \newblock \emph{Cubism For Fun}, 28:10--13, April 1992.
\bibitem{miup}
  MIUP 2024, Maratona Inter-Universit\'aria de Programa\c{c}\~ao.
  \newblock Problem B: Speed Cubing.
  \newblock University of Aveiro, 2024.
\bibitem{petrus}
  L.~Petrus.
  \newblock Rubik's Cube solution -- Petrus method.
  \newblock \url{https://lar5.com/cube/}, 1997, last updated
  2014.
\bibitem{reese}
  H.~Reese.
  \newblock The unlikely endurance of the Rubik's Cube.
  \newblock \emph{Undark}, 23 September 2020,
  \url{https://undark.org/2020/09/23/endurance-of-rubiks-cube/};
  republished as ``A brief history of the Rubik's Cube'' in
  \emph{Smithsonian Magazine}.
\bibitem{rokicki}
  T.~Rokicki, H.~Kociemba, M.~Davidson and J.~Dethridge.
  \newblock The diameter of the Rubik's Cube group is twenty.
  \newblock \emph{SIAM Journal on Discrete Mathematics},
    27(2):1082--1105, 2013.
\bibitem{lemelson}
  Lemelson-MIT Program.
  \newblock Erno Rubik.
  \newblock \url{https://lemelson.mit.edu/resources/erno-rubik},
  accessed December 2026.
\bibitem{rubik-cubed}
  E.~Rubik.
  \newblock \emph{Cubed: The Puzzle of Us All}.
  \newblock Flatiron Books, 2020.
\bibitem{rubiks-guide}
  Rubik's.
  \newblock How to solve the Rubik's Cube.
  \newblock \url{https://rubiks.com/solve-guide}, accessed
  December 2026.
\bibitem{singmaster}
  D.~Singmaster.
  \newblock \emph{Notes on Rubik's Magic Cube}.
  \newblock Enslow, Hillside, NJ, 1981.
\bibitem{wired}
  Wired.
  \newblock Jan.\ 30, 1975: Rubik applies for patent on Magic
  Cube.
  \newblock \url{https://www.wired.com/2009/01/dayintech-0130/},
  30 January 2009.
\bibitem{wiki-cfop}
  Wikipedia.
  \newblock CFOP method.
  \newblock \url{https://en.wikipedia.org/wiki/CFOP_method},
  accessed December 2026.
\bibitem{wiki-roux}
  Wikipedia.
  \newblock Gilles Roux.
  \newblock \url{https://en.wikipedia.org/wiki/Gilles_Roux},
  accessed December 2026.
\bibitem{ss-f2l}
  Speedsolving.com Wiki.
  \newblock First two layers (F2L).
  \newblock \url{https://www.speedsolving.com/wiki/index.php/F2L},
  accessed December 2026.
\bibitem{ss-oll}
  Speedsolving.com Wiki.
  \newblock OLL.
  \newblock \url{https://www.speedsolving.com/wiki/index.php/OLL},
  accessed December 2026.
\bibitem{ss-pll}
  Speedsolving.com Wiki.
  \newblock PLL.
  \newblock \url{https://www.speedsolving.com/wiki/index.php/PLL},
  accessed December 2026.
\bibitem{scdb-cmll}
  SpeedCubeDB.
  \newblock CMLL.
  \newblock \url{https://www.speedcubedb.com/a/3x3/CMLL},
  accessed December 2026.
\end{thebibliography}
\end{document}